\documentclass[11pt]{article}

\usepackage[T1]{fontenc}
\usepackage[margin=1in]{geometry}

\usepackage{amsmath, amssymb, amsthm, mathtools}

\usepackage{graphicx}
\usepackage{tikz, tikz-cd}
\usepackage{algorithm}
\usepackage[noend]{algpseudocode}
\usepackage{blkarray}
\usepackage{subcaption}

\usepackage{multirow}
\usepackage{booktabs}
\usepackage{siunitx}
\usepackage{tabularray}
\UseTblrLibrary{siunitx, booktabs}

\usepackage{authblk}

\usepackage{csquotes}
\usepackage[backend=biber, style=numeric-comp, defernumbers=true]{biblatex}
\usepackage{xspace}
\usepackage{hyperref}
\usepackage[capitalise,noabbrev]{cleveref}
\crefname{conjecture}{Conjecture}{Conjectures}
\Crefname{conjecture}{Conjecture}{Conjectures}

\newcommand{\eg}{\textit{e.g.}\@\xspace}
\newcommand{\ie}{\textit{i.e.}\@\xspace}

\def\N{\mathbb{N}}
\def\R{\mathbb{R}}
\def\Z{\mathbb{Z}}

\def\t{\mathbf{t}}

\def\Grobner{Gr\"obner}

\def\Celegansfull{\textit{Caenorhabditis elegans}}
\def\Celegans{\textit{C.~elegans}}

\def\Ring{\mathcal{R}}
\def\barcode{\mathcal{B}}

\newcommand{\catname}[1]{\mathbf{#1}}
\DeclareMathOperator*{\kmax}{kmax}

\DeclareMathOperator{\grade}{gr}
\DeclareMathOperator{\im}{im}

\DeclareMathOperator{\rank}{rank}
\DeclareMathOperator{\Syz}{Syz}

\DeclareMathOperator{\slice}{Slice}
\DeclareMathOperator{\Slice}{Slice}
\DeclareMathOperator{\piv}{piv}

\def\sublevel{\mathcal{S}^\uparrow}
\def\superlevel{\mathcal{S}^\downarrow}
\def\interlevel{\mathcal{S}^\updownarrow}
\def\functionrips{\Rips}

\def\Vect{\catname{Vect}}
\def\PersMod{\catname{PersMod}}
\def\Simp{\catname{Simp}}
\def\Top{\catname{Top}}

\def\Rips{\mathrm{Rips}}
\def\Int{\mathrm{Int}}
\def\op{\mathrm{op}}

\def\functionrips{\Rips^\uparrow}
\def\interlevelrips{\Rips^\updownarrow}
\def\dmsfiltration{\Rips^\updownarrow}

\def\id{\mathrm{id}}

\def\colex{\mathrm{colex}}

\algrenewcommand{\algorithmicrequire}{\textbf{Input:}}
\algrenewcommand{\algorithmicensure}{\textbf{Output:}}
\algnewcommand\algorithmicforeach{\textbf{for each}}
\algdef{S}[FOR]{ForEach}[1]{\algorithmicforeach\ #1\ \algorithmicdo}
\algnewcommand\algorithmicbreak{\textbf{break}}
\algnewcommand\Break{\State \algorithmicbreak{}}

\makeatletter
\newcommand{\providetheorem}[2]{\@ifundefined{#1}{\newtheorem{#1}[theorem]{#2}}{}}
\theoremstyle{plain}
\@ifundefined{theorem}{\newtheorem{theorem}{Theorem}}{}
\makeatother
\providetheorem{lemma}{Lemma}
\providetheorem{proposition}{Proposition}
\providetheorem{corollary}{Corollary}
\providetheorem{conjecture}{Conjecture}
\theoremstyle{definition}
\providetheorem{definition}{Definition}
\providetheorem{example}{Example}
\theoremstyle{remark}
\providetheorem{remark}{Remark}
\providetheorem{fact}{Fact}
\theoremstyle{plain}

\providecommand{\at}{@}
\newenvironment{keywords}{\par\medskip\noindent\textbf{Keywords:}\ }{\par}
\newenvironment{corrauthor}{\par\noindent\textbf{Correspondence:}\ }{\par}
\newenvironment{acknowledgements}{\section*{Acknowledgments}}{}
\newenvironment{contributions}{\section*{Author contributions}}{}
\newenvironment{interests}{\section*{Competing interests}}{}

\title{Topology of spatiotemporal trajectories}

\author[1,2,3]{Katherine Benjamin}
\author[1]{Oliver G\"afvert}
\author[1,2,3]{Hamid Rahkooy}
\author[2,3]{Silviana Amethyst}
\author[1,2,3,4,5]{Heather A. Harrington}
\affil[1]{Mathematical Institute, University of Oxford, Oxford, UK}
\affil[2]{Max Planck Institute of Molecular Cell Biology and Genetics, Dresden, Germany}
\affil[3]{Centre for Systems Biology, Dresden, Dresden, Germany}
\affil[4]{Centre for Human Genetics, University of Oxford, Oxford, UK}
\affil[5]{Faculty of Mathematics, Technische Universit\"at Dresden, Dresden, Germany}

\begin{document}

\begin{refsection}

\maketitle
\date{}

\begin{abstract}
Persistent homology (PH) is a tool in topological data analysis which describes the shape of data sets at multiple scales. While PH has been hugely successful, its applications have typically focused on static spatial behavior of natural systems. For real world applicability, it is often essential for data analytic tools to capture, simultaneously, dynamic and spatial behavior. Here we leverage recent theoretical developments in computational algebra and topology to implement a 3-parameter extension to PH that provides a comprehensive fingerprint of spatiotemporal data sets. We develop a sparse representation of spatiotemporal persistence landscapes based on minimal presentations and Gröbner bases, and extend the framework to forest clouds to accommodate branching trajectories. We illustrate this fingerprint on a range of synthetic examples, showing that it distinguishes subtle temporal behaviors that remain invisible to static methods. We then show how the fingerprint can be used in a machine learning context, to infer parameters of simulated swarm data from an agent-based model, improving predictive performance compared to single-parameter PH. Finally, we demonstrate its utility on real-world data by capturing the emergence of a sphere-like void in cell-tracking data of \Celegans{} embryogenesis.
\end{abstract}


\begin{corrauthor}
harrington\at mpi-cbg.de
\end{corrauthor}

\section*{Introduction}
\label{s:introduction}

Natural systems are characterized jointly by both their spatial and dynamic behaviors. While understanding each of these components in isolation has led to fundamental insights, the increasing availability of high-fidelity spatiotemporal data provides new opportunities for systematic analysis of both spatial and dynamic components simultaneously.

Topological data analysis (TDA) is a growing field of computational
mathematics which provides robust, interpretable summaries
of the shape of data. Single-parameter persistent homology (1PH) \cite{Zomorodian2005ComputingHomology}, one of its flagship tools, tracks topological features (e.g.\ connected components, loops, voids, and higher-order analogues) in data at multiple spatial scales (Figure~1A). This information is encapsulated by an algebraic object called a \emph{persistence module}, which is typically visualized by a interpretable summaries such as the \emph{barcode} and \emph{persistence landscape} (Figure 1B). 1PH has seen extensive applications across the sciences, including in materials science \cite{hiraoka2016Hierarchical, nakamura2015Persistent}, evolutionary biology \cite{chan2013Topology}, and neuroscience \cite{gardner2022Toroidal,giusti2016Two,kanari2019Objective}.

Extending persistent homology to the spatiotemporal setting is a hard problem. A number of approaches based on 1PH have been proposed and implemented, including zigzag persistence \cite{carlsson2010Zigzag, mcdonald2022Topological}, persistence vineyards \cite{cohen-steiner2006Vines, munch2013applications}, and Betti curves \cite{topaz2015Topological, bhaskar2019Analyzing}. CROCKER plots in particular have been applied to many real-world data sets~\cite{xian2022Capturing}. Since these extensions only include a single persistence parameter, it is always necessary to set this parameter as \emph{either} the spatial or the temporal dimension, naturally forgoing functoriality in the other. To capture both spatial and temporal topology in a single summary, Memoli and Kim have suggested the use of three parameters to simultaneously encode multiple time intervals and spatial scales \cite{kim2021Spatiotemporal} (Figure 1D). 

Multiparameter persistent homology (MPH), in comparison to 1PH, is able to encode the interplay of several different parameters beyond just scale. 
This increased complexity necessitates more sophisticated mathematical machinery, in particular because there is no complete summary of a multiparameter persistence module analogous to the persistence diagram in 1PH \cite{Carlsson2009ThePersistence}. Instead, practitioners seek out alternative summaries of the algebraic information contained within these modules, including persistence landscapes \cite{vipond2020Multiparameter}, persistence images \cite{carrier2020multiparameter}, and others \cite{harrington2019Stratifying}. While multiparameter persistence has seen a variety of real-world applications \cite{vipond2021Multiparameter, benjamin2024, carrier2020multiparameter, thomas2019Invariants, keller2018Persistent}, the leading software package is currently limited to only two parameters \cite{lesnick2015interactive}. Only recently have algorithms for the computation of minimal presentations of persistence modules in more than two parameters been developed~\cite{muphasa, dey2026computing}, but their practical applications remain unexplored.

Here we bridge this gap by integrating 3-parameter persistent homology with statistical and machine-learning methodologies, and showcase the application of \textit{spatiotemporal persistence landscapes} on a range of problems in collective dynamics and spatiotemporal data science (Figure~1E). This work extends the toolset of applicable persistent homology to handle noisy spatial data in dynamic processes, surpassing capabilities of 1PH. We develop a sparse representation that allows for efficient storage and computation of spatiotemporal persistence landscapes, and extend the underlying filtration to forest clouds to accommodate dynamic populations of agents. A full treatment of these mathematical contributions is available in the Supplementary Information.

We illustrate the spatiotemporal persistence landscape pipeline (Figure~1) via a zoo of synthetic examples and show that the addition of spatiotemporal information greatly improves the discriminative power of standard persistent homology (Figure~2).
Next, in collective motion, we integrate spatiotemporal persistence landscapes into a machine learning pipeline to predict simulation parameters of a D'Orsogna swarm model (Figure~3). Finally, in embryonic development, we utilize this 3PH filtration for forest clouds to provide a spatiotemporal fingerprint of cell dynamics in \Celegans{}. The persistence landscape is stable both across multiple samples and to missing data, revealing a reproducible topological signature of \Celegans{} development (Figure~4).

\begin{figure*}
    \centering
    \includegraphics[width=\linewidth]{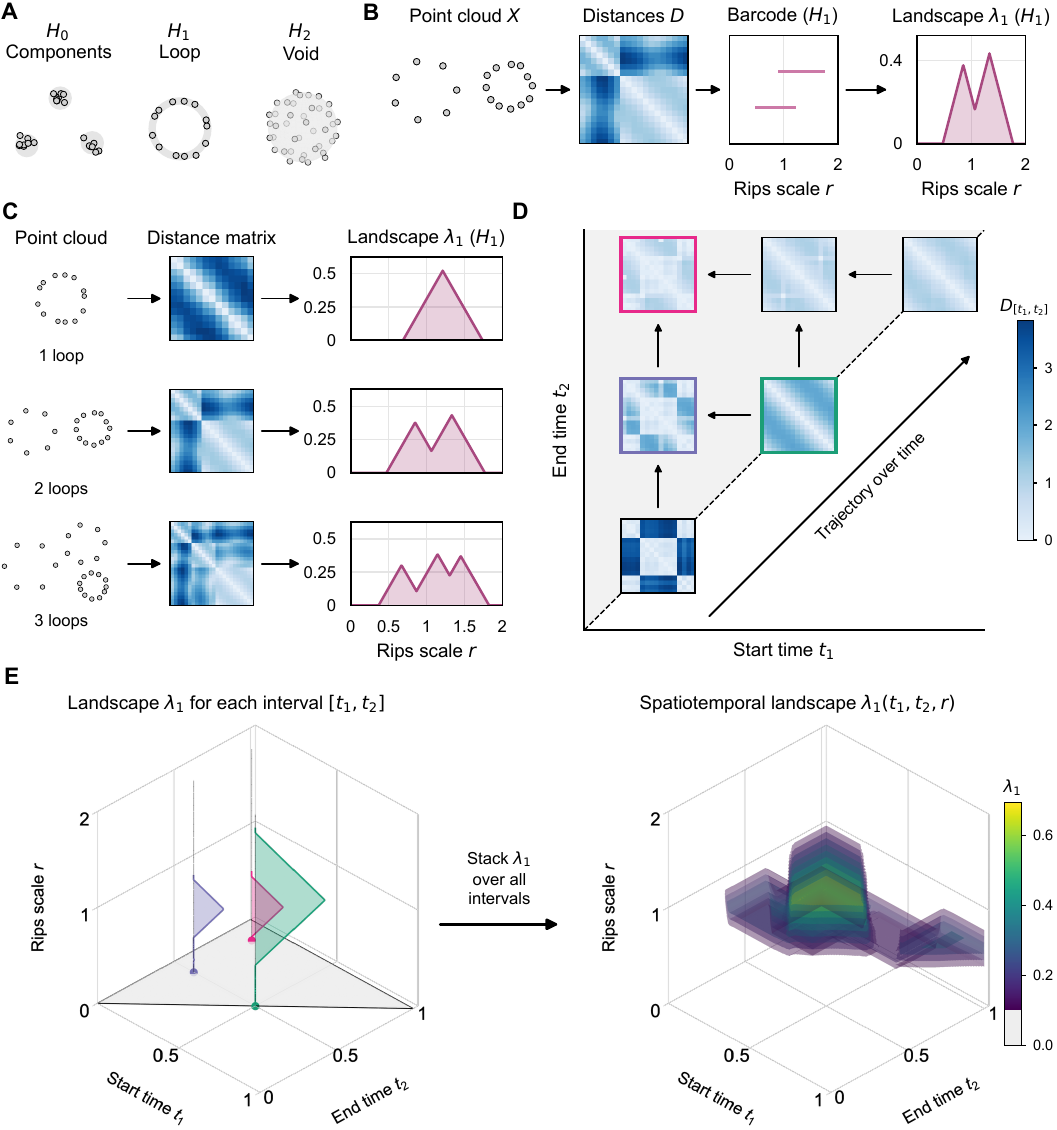}
    \caption{
    Spatiotemporal persistence landscapes pipeline.
\textbf{A} Homology in degrees zero, one, and two count connected components, loops, and voids respectively.
\textbf{B} The single parameter persistence pipeline. A point cloud can be represented by a distance matrix, which gives rise to a barcode and its persistence landscape.
\textbf{C} Persistence landscapes from distance matrices distinguish different topologies.
\textbf{D} In spatiotemporal persistence we start with a spatiotemporal trajectory represented as a sequence of point clouds. To each time interval we associate a corresponding distance matrix. The off-diagonal distance matrices are computed as the pointwise minimum of the distance matrices below and to the right.
\textbf{E} For each time interval we get a distance matrix and, following the pipeline in B, a single-parameter persistence landscape. By stacking these single-parameter persistence landscapes in 3D we arrive at a spatiotemporal persistence landscape, indexed by start time, end time, and scale.
}
    \label{fig:method}
\end{figure*}

\section*{Spatiotemporal persistence landscapes}
\label{s:spatiotemporal_landscapes}

There are three main ingredients to the spatiotemporal persistence landscape pipeline (Figure~1). First, we encode spatiotemporal trajectories in a 3-parameter filtration~\cite{kim2021Spatiotemporal}. Second, we leverage recent developments in the efficient computation of minimal presentations of 3-parameter persistence modules~\cite{muphasa, dey2026computing} to construct a sparse representation of the spatiotemporal persistence landscape. Third, we extend the spatiotemporal filtration to forest clouds, allowing us to study systems in which individual agents appear, disappear, or divide over time.

\subsection*{Spatiotemporal persistent homology}
\label{s:spatiotemp_ph}

Traditional 1-parameter persistent homology (Figure~1A--C) takes as input a point cloud viewed as a metric space \((X,d)\) and produces the \emph{Vietoris-Rips} filtration \(
        \{\mathrm{Rips}(X, d)_r\}_{r \geq 0}
    \). Here \(\mathrm{Rips}(X, d)_r\) is the simplicial complex whose simplices are non-empty subsets \(\sigma \subseteq X\) satisfying \(d(x,y) \leq r\) for all \(x, y \in \sigma\). In single-parameter persistent homology, we apply degree \(i\) homology \(H_i\) to this filtration to attain its \emph{persistence module in degree \(i\)} \(\{H_i(\mathrm{Rips}(X, d)_r)\}_{r \geq 0}\).

A \emph{spatiotemporal trajectory} consists of a finite collection of \emph{agents} \(X = (x_1, \dots, x_n)\) along with a time-varying family \(\{\gamma_t \colon X \to \R^D\}_{t=1}^T\) of embeddings of the agents into Euclidean space \(\R^D\). As time progresses, the topological structure of the embeddings \(\gamma_t(X)\) will vary, and our goal is to capture this variation.

We use multiparameter persistent homology (MPH) landscapes to characterize the multiscale, dynamic topology of spatiotemporal trajectories. Computing an MPH landscape requires a choice of parametrization, and we use the 3-parameter setup as introduced by Kim~\cite{kim2020Persistent} which takes the parameters to be a scale parameter and the start and end points of a time interval.

\begin{definition}
    Let \((X, \{\gamma_t\}_{t=1}^T)\) be a spatiotemporal trajectory. For a given time interval \((t_1, t_1+1, \dots, t_2)\) there exists a dissimilarity function on \(X\) given by
    \begin{equation}
        d_{t_1, t_2}(x, y) \coloneqq \min_{t_1 \leq t \leq t_2} \lVert \gamma_t(x) - \gamma_t(y) \rVert.
    \end{equation}
    The \emph{spatiotemporal-Rips} filtration is then given by
    \begin{equation}
        \mathrm{Rips}^\updownarrow_{t_1, t_2, r}(X, \{\gamma_t\}) \coloneqq \mathrm{Rips}(X, d_{t_1, t_2})_r.
    \end{equation}
\end{definition}



\paragraph{Sparse landscape computation}
Each simplex is assigned one or more minimal grades at which it enters $\mathrm{Rips}(X, d_{t_1, t_2})_r$. From the boundary matrices we use Muphasa~\cite{muphasa} to compute a minimal presentation, whose generators \(Z = \{z_1, \dots, z_n\}\) are homology classes ordered colexicographically by their birth grades, and whose relations record the grades at which generators die. Given a minimal \Grobner{} basis for the relations, we set \(S_i\) to be the set of grades of relations for which the generator \(z_i\) is the pivot. The generators and relations are used to compute the rank invariant $\rho(w,w')$, which measures how much homology persists between two grades, as follows:

\begin{theorem}\label{thm:rankinv-mt}
    Let $w \leq w'$ be grades that differ only in their Rips scale. Then the rank invariant $\rho(w, w')$ is equal to
    the number of $z_i\in Z$ satisfying:
    \begin{equation}
        \grade(z_i)\leq w \text{ and } g \not\leq w' \text{ for all } g \in S_i.
    \end{equation}
\end{theorem}

In other words, along the Rips scale axis we can compute the rank invariant, and therefore the persistence landscape, by counting generators and relations instead of via a matrix reduction (SI Algorithm~\ref{alg:landscapes}). We refer to the collection \(\{(z_i,S_i)\}_{1\leq i\leq n}\) as a \emph{sparse representation} of the spatiotemporal persistence landscape.

\paragraph{Forest clouds}
The individual points within a point cloud on which persistent homology operates are assumed to exist at all times. But in the \Celegans{} data~\cite{hirsch2022tracking} and other cell tracks, this assumption is violated. For example, a track can split due to mitosis, it can start or stop because tracking is unsuccessful, or a cell could die. We therefore introduce the notion of a \emph{forest cloud} to capture this behavior.

\begin{definition}
    A \emph{forest cloud} consists of a set of points \(X_t\) for each time \(1 \leq t \leq T\) along with a series of spatial embeddings \(\gamma_t \colon X_t \to \R^D\). In addition, we have a sequence of \emph{descendant} maps \(\xi_t \colon X_t \to \mathcal{P}(X_{t+1})\) for each \(1 \leq t < T\) such that every \(y \in X_{t+1}\) lies in \(\xi_t(x)\) for at most one \(x \in X_t\). If \(y \in \xi_t(x)\) we say that \(x\) is the \emph{parent} of \(y\) and \(y\) is a \emph{child} of \(x\).
\end{definition}

In order to compute spatiotemporal-Rips filtrations of forest clouds, we describe a procedure for transforming a forest cloud into a time-varying (pseudo)metric space. For a forest cloud as above, let \(\mathcal{L}\) be its set of leaves, i.e.\ the set of all points across time which have no children. We will describe a time-varying (pseudo)metric on \(\mathcal{L}\) as follows. Take two leaves \(L_1, L_2 \in \mathcal{L}\) and consider a time \(t\). If both the \(L_i\) are present at time \(t\), either themselves or via an ancestor (i.e.\ a transitive parent), then \(d_t(L_1, L_2)\) is defined to be the distance between those two points under the embedding \(\gamma_t\). Otherwise, \(d_t(L_1, L_2) = \infty\). From this sequence of (pseudo)metrics we can compute a spatiotemporal-Rips filtration as before, where a leaf is a vertex in a time window only if it is present at some time in that window (SI~\Cref{s:forest_cloud}).

\section*{Results}
\label{s:results}

\begin{figure*}
    \centering
    \includegraphics[width=\linewidth]{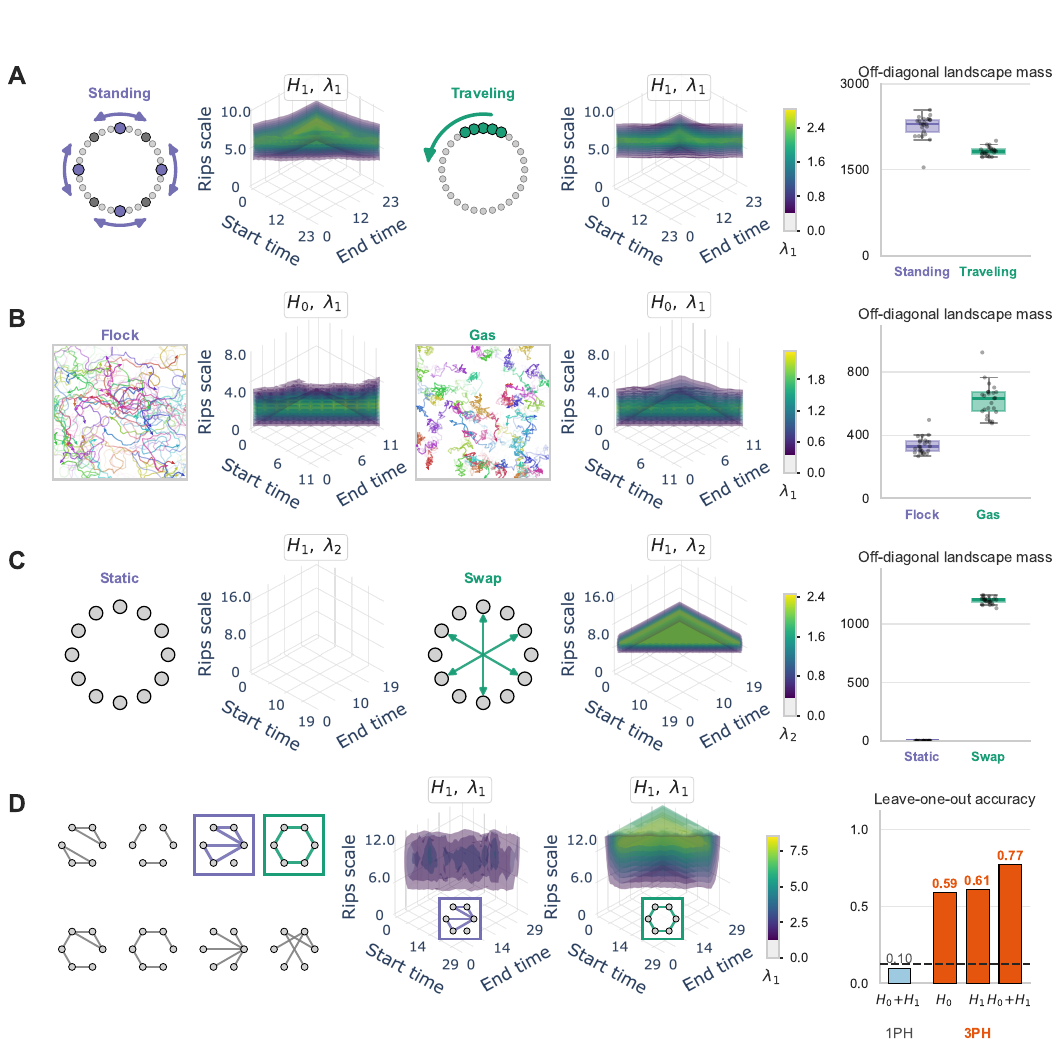}
    \caption{ Toy examples of spatiotemporal trajectories which can be distinguished by 3-parameter persistence but not 1-parameter persistence.
\textbf{A} A standing wave and a traveling wave, with their corresponding spatiotemporal landscapes.
\textbf{B} A flock, where moving agents have some cohesion, versus a gas-like system with fully random motion.
\textbf{C} A static ring of points, versus a trajectory where antipodal points trade places across time.  
\textbf{D} Eight network topologies according to which commuter agents move, all indistinguishable by 1-parameter persistence.  The two highlighted show their landscapes. 
    }
    \label{fig:zoo}
\end{figure*}

\subsection*{A spatiotemporal zoo}

We illustrate the behavior of spatiotemporal persistence landscapes on purpose-built synthetic data. We designed four data sets of spatiotemporal trajectories, each with two or more classes which are distinguished poorly, or not at all, by static persistent homology but which can be separated well by their spatiotemporal topology. For each input trajectory we computed its spatiotemporal persistence landscape as described in Materials and Methods. For a given class we then display its average persistence landscape. For the first three examples we display the `off-diagonal' landscape mass which measures the contribution of the non-static features in the landscape, and for the fourth example we display classification accuracy.

The first example (Figure 2A) is a cyclic wave model in two regimes:  one standing wave and one traveling wave. Instantaneously the point clouds in both trajectories appear as single loops. However, spatiotemporal persistence is able to detect the migrating proximity pattern which circles around the ring. This is realized in lower off-diagonal \(H_1\) mass in the traveling wave trajectories compared to the standing wave trajectories. 

The second example is a simple agent-based flocking model (Figure 2B). The two classes differ only in the noise added to each agent's heading at every step. In the \textit{Flock} class the noise is low and neighboring headings remain correlated, whereas in the \textit{Gas} class the noise is high and they decorrelate. As a result, the \textit{Flock} class experiences greater intermixing and has lower off-diagonal mass in degree-0 homology (connected components) in comparison to the \textit{Gas} class.

The third example is engineered to have an extra topological feature visible only in the temporal axis (Figure 2C). Twelve points are organized in a ring, producing a standard degree-1 homological feature. In the \textit{Static} class this arrangement does not change. In the \textit{Swap} class, a subset of points are periodically swapped with their antipodal opposites. This creates an extra homological feature, which is detected by the second landscape layer \(\lambda_2\) in the \textit{Swap} class. In this example, static 1-parameter persistent homology cannot distinguish between the two classes.

The fourth example is inspired by epidemiology and contagions \cite{taylor2015topological} and temporal networks \cite{holme2012temporal, myers2023temporal} (Figure 2D). Eight different network topologies on the same underlying six-point point set are defined. On each point set we run an agent-based simulation, populated by some stationary agents, and some `commuter' agents which travel back and forth along the edges of the underlying network topology. These commutes alter the connectivity structure of the graph over time, producing an evolving spatiotemporal topology. Static persistent homology is unable to distinguish these dynamic networks, however the full spatiotemporal landscape achieves classification accuracies of \num{0.59} with \(H_0
\), \num{0.61} with \(H_1\), and \num{0.77} with \(H_0\) and \(H_1\) combined (Figure~2D). 

\begin{figure*}
    \centering
    \includegraphics[width=\linewidth]{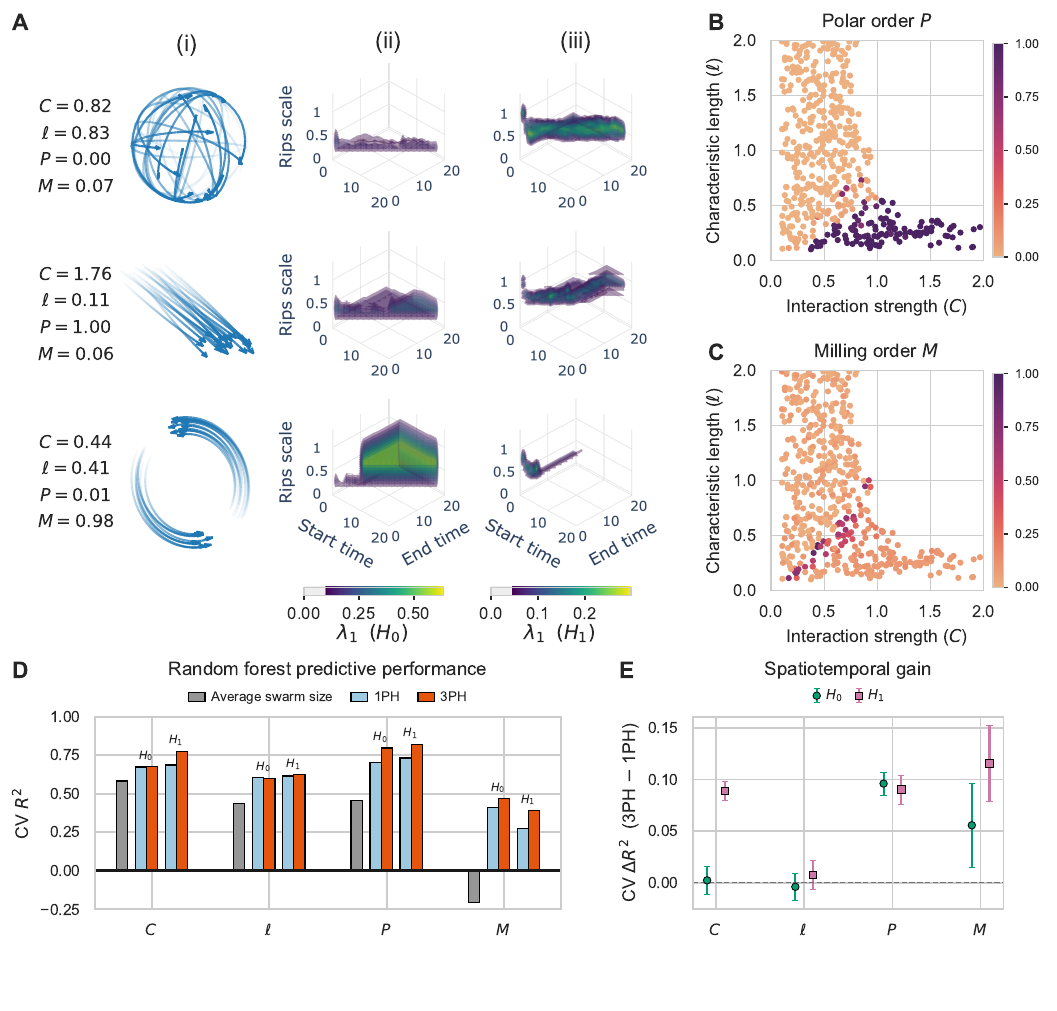}
    \caption{Spatiotemporal persistent homology better infers swarming parameters.
    \textbf{A} Three example trajectories and their persistence landscapes. (i) Trajectory snapshots. (ii) The first layer \(\lambda_1\) of the spatiotemporal persistence landscape in homology degree 0 (\(H_0\)). (iii) The first layer \(\lambda_1\) of the spatiotemporal persistence landscape in homology of degree 1 (\(H_1\)). \textbf{B}--\textbf{C} The space of trajectories arranged by their simulation parameters (interaction strength \(C\) and characteristic length \(\ell\)). Colored by \textbf{B}: polar order \(P\) and \textbf{C}: milling order \(M\). \textbf{D} Mean predictive performance (5-fold cross-validated \(R^2\), 3 repeats) of the random forest regressor against different targets and with different input feature sets. \textbf{E} Mean per-fold improvement between the 3PH and 1PH feature sets against each target. Error bars show paired \qty{95}{\percent} \(t\)-confidence intervals over the 15 folds.}
    \label{fig:swarm}
\end{figure*}

\subsection*{Swarm dynamics}
\label{s:results_swarm}

We next aimed to explore the utility of the spatiotemporal landscape in a machine learning context. For this task we considered a data set of 500 simulated D'Orsogna 3D swarm trajectories~\cite{dorsogna2006SelfPropelled} as previously studied by~\textcite{giusti2023Signatures} (see Materials and Methods). In this data set, two free parameters were varied: interaction strength \(C\) and characteristic length \(\ell\). The goal of this section is to evaluate both how well the spatiotemporal landscapes can be used to recover these two parameters, as well as two further emergent properties of the trajectories: the polar order \(P\) and the milling order \(M\). To compare 3PH to 1PH, we performed an ablation analysis where the off-diagonal points of the spatiotemporal persistence landscape were ignored, simulating the result of computing static 1PH at each instantaneous time point along the trajectory.

To this end, we computed spatiotemporal persistence landscapes of all \(500\) trajectories as described in Materials and Methods. Figure 3A shows three example trajectory traces with distinct behavior, along with the first layer \(\lambda_1\) of their persistence landscapes in both homology degrees 0 and 1. The three examples are: a disordered swarm with no polar or milling behavior (\(C=0.82\), \(\ell = 0.83\)); a polar swarm (\(C=1.76\), \(\ell=0.11\)); and a milling swarm (\(C=0.44, \ell=0.41\)). The distributions of the polar and milling orders in parameter space are shown in Figures 3B and C respectively. All three example swarms exhibit distinct landscape behavior in both homology degrees. The milling swarm is particularly interesting. In degree 0, a temporally persistent feature develops roughly \qty{32}{\percent} into the simulation, corresponding precisely to when milling behavior becomes fully established in the swarm. Counter-intuitively, the milling swarm exhibits much less \(H_1\) activation than the other two swarms, despite the fact that milling corresponds to `cyclic' behavior. This behavior arises because this specific swarm settles into a binary structure where two clusters of agents orbit a common center, and Vietoris-Rips filtrations require the presence of at least four distinct units in order to form a degree-1 feature.

We then used a random-forest regressor to infer the four target quantities \(C\), \(\ell\), \(P\), and \(M\) on a range of different feature sets (Figure 3D). In each case we performed \(5\)-fold cross-validation with \(3\) repeats, and report the mean \(R^2\) for each feature set and target pair. 
As a baseline we used the average swarm size (see Materials and Methods) which can be seen to account for a moderate amount of variation in both the free parameters \(C\) (\(R^2 = 0.58\)) and \(\ell\) (\(R^2 = 0.44\)) as well as the polar order \(P\) (\(R^2 = 0.46\)). Notably, the average swarm size was unable to recover any information about the milling order \(M\) (\(R^2 = -0.21\)). Now, for each homology degree we computed a dense 3PH spatiotemporal landscape, and then used a pipeline of PCA (\(n=50\) components) followed by the same random forest regression to predict each target. 
We also restricted to just the diagonal points in the landscape (Start time = End time) and input these features into the same pipeline to simulate the performance of 1PH on the same benchmark. In line with previous results~\cite{giusti2023Signatures}, we found that 1PH is strongly predictive (e.g.\ \(R^2 = 0.69\) for \(C\)) and consistently outperforms the swarm size baseline on all four targets. 
Interestingly, \(H_0\) and \(H_1\) both perform very similarly under 1PH for all targets except for the milling order \(M,\) where \(H_0\) (\(R^2 = 0.41\)) performs substantially better than \(H_1\) (\(R^2=0.28\)).

We found that the 3PH features are the most predictive overall, reaching \(R^2 = 0.78\) for \(C\) and \(R^2 = 0.84\) for \(P\), which is unsurprising given that they are a superset of the 1PH features. 
To directly compare 3PH to 1PH, we computed the cross-validated mean spatiotemporal gain between the 3PH and 1PH feature sets on each target and homology degree pair (Figure 3E). 
These results allow us to see where the spatiotemporal topology carries more information than the static topology alone. We found that 3PH sees an increase of \num{\sim 0.1} in \(R^2\) in (i) both homology degrees for the polar order \(P\), and (ii) just degree-1 homology in the interaction strength \(C\). 
For the milling order \(M\) there was a significant increase in both homology degrees, larger in degree~1 (\(\Delta R^2 = 0.12\)) than in degree 0 (\(\Delta R^2 = 0.06\)). 
These results show that the spatiotemporal information carries additional predictive power which is inaccessible to static persistent homology. However, we found that the inclusion of spatiotemporal information provided no benefit to the prediction of the characteristic length \(\ell\), suggesting that this parameter is only captured statically. 

We also investigated combining the \(H_0\) and \(H_1\) feature sets in both the 1PH and 3PH settings, to see if any information is contained in their combination. However, except for \(C\) under 1PH (\(\Delta R^2 = 0.03\)), this combined feature set performed no better than the better of the two degrees, suggesting that the two degrees carry largely overlapping information. See Supplementary Tables~\ref{si:swarm_r2} and~\ref{si:swarm_gain}.

\subsection*{\Celegansfull{} embryo development}
\label{s:results_c_elegans}

\begin{figure*}
    \centering
    \includegraphics[width=0.9\linewidth]{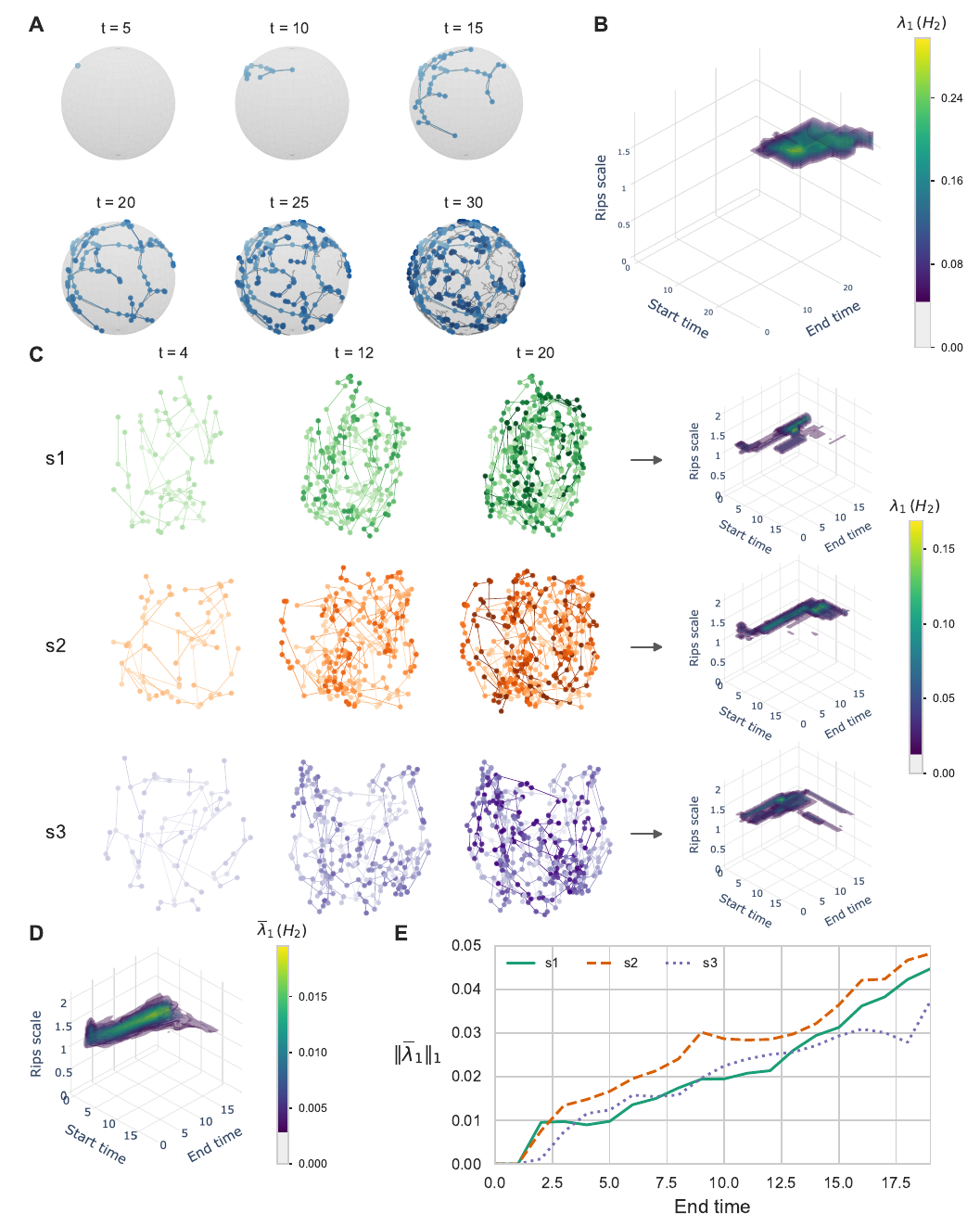} 
    \caption{
    3PH effectively computes homology for spatiotemporal trees and forests.
    \textbf{A} Evolution of simulated cell division around a sphere. Complete simulated data in gray is sampled to much smaller trees depicted in color, with saturation indicating time.  
    \textbf{B} Degree-2 persistence landscape \(\lambda_1\) for the simulated cell division data. A feature in \(H_2\) appears at Rips scales between approximately \num{0.9} and \num{1.8}, matching the underlying sphere geometry of the simulation (diameter \num{2}). 
    \textbf{C}  Left: Three iteratively backsampled forest clouds from cell tracks for developing \Celegans{} embryos.  Each panel depicts the time series forest cloud up to that time point. 
    Markers indicate cell nuclei, and line segments are movement between time steps including cell division. Right: Degree-2 persistence landscapes \(\lambda_1\) for each example forest cloud.
    \textbf{D} Average landscape of all of the subsampled runs, over all three embryos. A strong \(H_2\) feature appears, corresponding to the sphere-like geometry of the developing embryo.
    \textbf{E} Per-embryo average landscape norm with respect to the start-time and Rips-scale parameters: \(\lVert \lambda \rVert_1(t_2) \coloneqq \int_{t_1} \int_r \lambda(t_1, t_2, r) \, dr \, dt_1. \) As time progresses, the \(H_2\) signal in the embryos develops, tracking the development of cells in a sphere-like structure within the \Celegans{} eggshell.
    }
    \label{fig:mskcc}
\end{figure*}

In this section we will see how this filtration can be used to study real-world cell-tracking data by detecting the formation of a sphere-like void in the developing \Celegansfull{} embryo.

In many settings, spatiotemporal trajectories do not have a strictly static point set. For example, in cell-tracking data cells will divide and die. More generally, data sets often come with incomplete or messy tracking data and it cannot be expected that every cell is precisely tracked for the entire time window. To overcome this limitation, we extended the spatiotemporal-Rips filtration to accommodate incomplete and tree- and forest-like data (Materials and Methods). 

As a proof of concept, we first computed the spatiotemporal persistence of a simulated tree-like data set evolving into a sphere-like structure (Figure 4A). Starting from a single cell, the population repeatedly divides and the resulting tree structure grows to encapsulate a fixed sphere. We computed the degree-2 spatiotemporal persistence landscape of this simulated data set (Figure 4B) and found the emergence of a single \(H_2\) feature. Note that this feature exists at Rips scales between approximately \num{0.9} and \num{1.8}, bounded above by the sphere diameter of $2$. This simulated example confirms that the spatiotemporal persistence pipeline is able to detect the emergence of void-like features in evolving tree-like data.

We next applied our pipeline to real-world data of \Celegans{} imaging data~\cite{mskcc_confocal} with cell lineage tracks as previously reported~\cite{hirsch2022tracking}. This data set contains three \Celegans{} embryo tracks, each starting from just two cells at \(t=0\) (Figure 4C; left). After taking 30 subsamples for each embryo (see Materials and Methods) we then computed spatiotemporal persistence landscapes for each subsample (Figure 4C; right). Figure 4D shows the average spatiotemporal persistence landscape in degree-2 homology over all subsamples of all embryos. We can see the presence of a single \(H_2\) feature, analogously to the simulated data. Importantly, this feature is only present on the off-diagonal points, meaning that it is only accessible to spatiotemporal methods rather than static methods. Furthermore, by computing the landscape norm at different end times we can track the development of the sphere-like feature in each embryo over time (Figure 4E).

\section*{Discussion}\label{s:discussion}

In this paper, we present 3-parameter persistence landscapes as a robust fingerprint of the multiscale structure of spatiotemporal data. In doing so, we sidestep the need to analyze data at fixed thresholds in space or snapshots in time. Furthermore, these spatiotemporal persistence landscapes seamlessly integrate into machine learning pipelines to enable quantification, inference, and classification across a range of applications.

The addition of temporal information into the persistent homology pipeline increases computational complexity and reduces interpretability compared to standard single-parameter persistence. However, this additional complexity allows for the quantification of more subtle, higher-order interactions of complex systems across space and time.  In this direction, we infer swarm dynamics and take averages of degree-2 homology in spatiotemporal forest data for developing \Celegans{} embryos. 

This proposal of a computable vectorization of spatiotemporal dynamics will unlock new interpretations of complex data sets across the full spectrum of natural phenomena, ranging from molecular condensates \cite{richter2025protocol} to cosmology \cite{wilding2021persistent}.  Instead of focusing on narrow slices in time and space, researchers will be able to comprehensively analyze and interrogate the full structure of their models and experiments.

\section*{Materials and Methods}\label{s:methods}

\subsection*{Spatiotemporal zoo}

\paragraph{Landscape statistics and features} For each input trajectory, we compute its spatiotemporal persistence landscape at the full time-interval range and with a discretized Rips scale set of \(N\) evenly spaced scales where \(N\) is fixed independently for each experiment. For a given landscape layer \(\lambda,\) we define its off-diagonal mass to be \begin{equation}\sum_{t_1 < t_2} \int_r \lambda(t_1, t_2, r)\, dr\end{equation} In this paper we discretely approximate this value by \begin{equation}\sum_{t_1 < t_2} \sum_{r=r_\mathrm{min}}^{r = r_{\mathrm{max}}} \lambda(t_1, t_2, r) \cdot \Delta_r.\end{equation} For classification of network topologies, we turn the landscape into a feature vector by flattening and concatenating its first five layers \(\lambda_1, \dots, \lambda_5.\) In the \(H_0 + H_1\) case we also concatenate these two feature vectors. We then compute 50 principal components and use them as input into a random forest classifier. We then report leave-one-out accuracy of this classifier. For the 1PH baseline, we first restrict to the diagonal points (where \(t_1 = t_2\)) and then continue with the same pipeline.

\paragraph{Standing vs traveling waves}
Here we arrange 28 tangentially oscillating points around a circle. The angle of each point \(0 \leq i \leq 27\) at time \(t\) is given by:
\begin{equation}
    \theta_i(t) = \phi_i + 0.6 \sin\psi_i(t),
\end{equation}
where \(\phi_i = 2\pi i / 28\) is a per-point angular displacement and \(\psi_i(t)\) is a phase dependent on the class. In the Standing class we have
\begin{equation}
    \psi_i(t) = 1.2 \cos (2 \phi_i)\cos(\omega t),
\end{equation} and in the Traveling class we have \begin{equation}
    \psi_i(t) = 1.2 \cos (2\phi_i - \omega t)
\end{equation} where \(\omega\) is fixed per simulation. Given these angles, we then set the position of point \(i\) to be \begin{equation}
    p_i = (5 \cos \theta_i(t), 5 \sin \theta_i(t))
\end{equation} and apply a small per-simulation jitter to break symmetry. This setup results in a standing wave pattern for the Standing class, with four antinodes and four nodes, and a traveling wave pattern for the Traveling class.

\paragraph{Flock vs Gas}
We simulate a Vicsek model~\cite{vicsek1995Novel} of 50 agents moving at constant speed \(0.6\) in a \(20 \times 20\) box with reflecting walls, for 60 time steps. At each step, every agent turns to the average heading of the agents within distance \(1.5\) of it, plus a random angle drawn uniformly from \([-\eta\pi, \eta\pi]\). The two classes differ only in the noise level: \(\eta = 0.4\) for \textit{Flock} and \(\eta = 1.6\) for \textit{Gas}.

\paragraph{Static vs Swap} Twelve points are arranged in a circle, and every 5 time steps the ring moves to a new rotation. In the \textit{Static} class the points keep the same ordering and relative positions. In the \textit{Swap} class, each move also causes odd-numbered points to swap with their antipodal counterparts. We additionally apply a small perturbation at each time.

\paragraph{Network topologies}

Here we simulate agents moving according to different network topologies. In every class, we arrange six hubs in a circle, with each hub containing two permanent agents. In addition, six commuter agents are distributed along the edges. Commuter agents travel back and forth along their assigned edges at constant speed, waiting for a random time at each end.

\subsection*{Data processing}

This section describes how we prepared the data used to compute the sparse landscapes reported in the Results section.

\paragraph{Swarm dynamics}

For the swarm dynamics experiment we used a data set of swarm simulations from~\cite{giusti2023Signatures}. In particular these are simulations from a 3D D'Orsogna model~\cite{dorsogna2006SelfPropelled} in which each agent is modeled with propulsive and drag effects as well as both repulsive and attractive interactions with the other agents. Giusti and Lee produced 500 instances of the simulation over 200 time steps as follows. The mass, propulsion, and drag parameters were fixed at standard values for all simulations. The initial positions of the \(N = 200\) agents were chosen uniformly at random in the unit cube \([0,1]^3\) with initial velocity sampled from a Gaussian. The remaining two free parameters---interaction strength \(C\) and characteristic length \(\ell\)---were independently chosen uniformly at random from the interval \([0.1,2].\) Unbounded simulations, defined as a simulation where any agent has moved too far away from its start position by the halfway mark, were discarded, and the simulation was repeated until 500 bounded instances were produced. For each simulation we took the first 30 agents at 20 evenly spaced time steps, and normalized by dividing by the time-averaged RMSD of the agents from their centroid, which we call the \emph{average swarm size}. We computed the first layer \(\lambda_1\) of the spatiotemporal persistence landscapes in homology degrees 0 and 1, evaluated at every time window and at 100 evenly spaced Rips scales. We used the simulation parameters \(C\) and \(\ell\) as well as the polar order \(P\) and milling order \(M\), each averaged over the last 40 time steps, as regression targets. We reduced each persistence feature set to 50 principal components and used a random forest regressor with 150 trees for each target.

\paragraph{Simulated cells forming a sphere}

To demonstrate degree-two multiparameter persistent homology, we simulated cells dividing and moving as they form a unit sphere.  To demonstrate computation of a forest cloud, we used a single cell population, with a single cell starting at a random point on the sphere.  Gradient descent pulls the points toward a sphere while simple repulsion pushes them away from each other.  The cell movements are projected back to the sphere with every step. Figure 4A depicts the complete data set in gray, while the colored points in the panels show the result of doing an iterative backsample of the cells down to $20$ points in each of $30$ evenly-spaced time samples.

\paragraph{\Celegans{} embryo development}

For the forest clouds used to compute sparse landscapes for developing embryos of \Celegans{}, we     used all three of the provided track files at \cite{mskcc_confocal}. Each experiment and set of tracks has exactly two trees of cell lineage, both spanning the entire experiment duration; at $t=0$ there are exactly two cells.  A summary of the data sets is in Table~\ref{tab:c_elegans_data}.

\begin{table}
\centering\small
\begin{tabular}{c c c c c}
\# & Trees & Cells in tree & Cells in last frame & Frames\\ \hline
   1 & $2$ & $945$, $367$ & $426$, $177$ & $400$ \\
   2 & $2$ & $943$, $365$ & $435$, $174$ & $376$ \\
   3 & $2$ & $939$, $367$ & $427$, $172$ & $370$
\end{tabular}
\caption{Three sets of \Celegans{} embryo development cell tracks \cite{mskcc_confocal}.}
\label{tab:c_elegans_data}
\end{table}

To produce the data for computing persistence landscapes, we drew pseudo-random samples using the iterative backsample method, with 20 time samples, 20 points per time sample, and 30 random seeds. We also normalized each sample so that its final timestep has unit RMSD. The spatiotemporal trajectories of one sample are in Figure~4C, where we see trajectories with saturation depicting time.

\subsection*{Data, Materials, and Software Availability}

Spatiotemporal persistence landscapes were computed with muphasa-ls~\cite{muphasa_ls_zenodo}, which is based on muphasa~\cite{muphasa}. Forest-cloud simulation and iterative backsampling were computed with Treecloud~\cite{treecloud_zenodo}. Code and newly generated data for the experiments in this paper have been deposited in~\cite{experiments_zenodo}. The swarm simulations were published in~\cite{giusti2023Signatures}, and the \Celegans{} data are available from~\cite{mskcc_confocal}.

\subsection*{Use of artificial intelligence}

Claude Opus 4.8 and 5.5 assisted with development of the software packages, experiment code, and figure generation code. Claude Opus 5.5 additionally assisted in simplifying the proof of Theorem~1.

\begin{acknowledgements}
O.G., K.B. and H.A.H were members of the Centre for Topological Data Analysis funded by the EPSRC grant ‘New Approaches to Data Science: Application Driven Topological Data Analysis’ EP/R018472/1. K.B, S.A. and H.A.H  are members of the EPSRC International Centre-to-Centre Collaboration grant EP/Z531224/1 . O.G. was partially supported by Celgene/Bristol Myers Squibb to develop methods for single cell biology. HAH and H.R. were partially supported by Royal Society University Research Fellowship and Renewal  UF150238,  URF\textbackslash R\textbackslash 211032 and  Enhancement grant EPSRC EP/R018472/1. For the purpose of Open Access, the authors have applied a CC BY public copyright licence to any Author Accepted Manuscript (AAM) version arising from this submission. KB was supported by the JT Hamilton and EPSRC Scholarship. 
For the purpose of open access, the authors have applied a Creative Commons Attribution (CC BY) license to any Author Accepted Manuscript version arising from this submission.
We would like to thank the following Services and Facilities of the MPI-CBG for their support: The IT Infrastructure Group and Oscar Gonzales.
\end{acknowledgements}

\begin{contributions}
All authors developed the underlying mathematical methods. KB, OG, and SA provided software implementations. KB, SA, and HAH performed data analysis. All authors wrote the manuscript.
\end{contributions}

\begin{interests}
The authors declare no conflict of interest.
\end{interests}

\printbibliography

\end{refsection}

\begin{refsection}
\newrefcontext[labelprefix=S]
 
\clearpage
 
\setcounter{section}{0}
\setcounter{figure}{0}
\setcounter{equation}{0}
\setcounter{theorem}{0}
\renewcommand{\thesection}{S\arabic{section}}
\renewcommand{\thefigure}{S\arabic{figure}}
\renewcommand{\theequation}{S\arabic{equation}}
\renewcommand{\thetheorem}{S\arabic{theorem}}
 
\renewcommand{\theHsection}{S\arabic{section}}
\renewcommand{\theHfigure}{S\arabic{figure}}
\renewcommand{\theHequation}{S\arabic{equation}}
\renewcommand{\theHtheorem}{S\arabic{theorem}}

\section*{Supplementary Information}
\raggedbottom
\section{Multiparameter persistence landscapes}

The purpose of this note is to explain the technical background of our algorithm for computing persistence landscapes. In \cref{sec:phbackground} we cover the basic notation of persistent homology. In \cref{sec:gbs} we cover minimal presentations and \Grobner{} bases. In \cref{sec:sparserep} we introduce the sparse representation for computing the rank invariant, and provide an algorithm for fast computation of multiparameter persistence landscapes from a minimal presentation and a \Grobner{} basis of its relations.

\subsection{Persistent homology background} \label{sec:phbackground}

\subsubsection{Filtrations and persistence modules}

The persistent homology pipeline can be summarized as follows:

\[
  \text{Data} \rightarrow \text{Filtration}
  \xrightarrow{\text{Homology}} \text{Persistence module} \rightarrow
  \text{Vectorization.}
\]
We begin by studying the start of this pipeline: how a filtration of
simplicial complexes can be defined on a data set and how it gives
rise to an algebraic object known as a persistence module which
encodes the filtration's homological content.

\begin{definition}
  An \emph{(abstract) simplicial complex \(K\)} consists of
  \begin{enumerate}
    \item A finite set of \emph{vertices \(V(K)\)};
    \item A set \(\Sigma(K)\) consisting of non-empty subsets of
      \(V(K)\) called \emph{simplices.}
  \end{enumerate}
  The set \(\Sigma(K)\) must satisfy:
  \begin{enumerate}
    \item For every vertex \(v \in V(K)\) there is a simplex \(\{v\}
      \in \Sigma(K)\);
    \item If \(\sigma \subseteq V(K)\) is non-empty and \(\sigma
      \subseteq \tau\) for some simplex \(\tau \in \Sigma(K)\) then
      \(\sigma\) is also a simplex: \(\sigma \in \Sigma(K).\)
  \end{enumerate}
\end{definition}

If \(K\) and \(L\) are two simplicial complexes, a \emph{simplicial
map} \(f \colon K \to L\) from \(K\) to \(L\) consists of a map of
vertices \(f \colon V(K) \to V(L)\) satisfying \(f(\sigma) \in
\Sigma(L)\) for every simplex \(\sigma \in \Sigma(K).\) Simplicial
complexes together with simplicial maps form a category which we
denote by \(\Simp\).

Suppose \(K\) is a simplicial complex and consider a subset \(\Sigma'
\subseteq \Sigma(K)\) of simplices that is itself closed under
subsets (\ie \(\emptyset \neq \sigma \subseteq \tau \in \Sigma'
\implies \sigma \in \Sigma'\)). We can form a new simplicial complex
\(K'\) by setting \(V(K')\) to be the set of all singletons in
\(\Sigma'\) and \(\Sigma(K') = \Sigma'.\) We say that \(K'\) is a
\emph{subcomplex} of \(K\) and write \(K' \subseteq K.\) Note that if
\(K' \subseteq K\) then there is a canonical simplicial map \(K' \to
K\) given by the inclusion \(V(K') \subseteq V(K).\)

\begin{definition}
  Let \((P, \leq)\) be a poset. A \emph{\(P\)-filtration} \(F\) consists of
  a collection \((F_x)_{x \in P}\) of topological spaces (or
  simplicial complexes) such that
  \(F_x \subseteq F_y\) whenever \(x \leq y.\)
\end{definition}

Note that, viewing \((P, \leq)\) as a category with objects the
elements of \(P\) and a single morphism \(x \to y\) whenever
\(x \leq y\), every \(P\)-filtration is also a functor
\(F \colon (P, \leq) \to \Top\) (or \(\Simp\)).\footnote{However, note that
  not every such functor is a filtration, since functoriality does not
guarantee that the maps are inclusions.} We also remark that it is
not necessary to specify the maps between the spaces \(F_x\), since
they are required by definition to be related by inclusions.

Of particular interest in topological data analysis is the case
\(P = T^r\) where \(T\) is a total order (\eg \(T = \R\) or \(T =
\Z\)) and \(T^r\) is a product of sets equipped with the following
poset structure:
\begin{equation}\label{eq:productorder}
  (s_1, s_2, \dots, s_r) \leq (t_1, t_2, \dots, t_r) \iff s_i \leq
  t_i \text{ for all } i \in \{1, \dots, r\}.
\end{equation}
We refer to these filtrations as \emph{\(r\)-parameter filtrations,}
or \emph{multifiltrations}. When \(r=2\) (resp.\ \(r=3\)) we call
them \emph{bifiltrations} (\emph{trifiltrations}).

\begin{definition}[Sublevel filtration]\label{def:sublevel}
  Let \(P\) be a poset and \(X\) a topological space.
  If \(f \colon X \to P\) is an arbitrary function then the
  \emph{sublevel} filtration \(\sublevel(f) \colon P \to \Top\) is
  given by setting
  \begin{equation}\sublevel(f)_x = f^{-1}\left(\{y \in P : y \leq x \}\right).
  \end{equation}
\end{definition}

\begin{definition}[Vietoris-Rips filtration]\label{def:vietoris-rips}
  Let \((X,d)\) be a finite metric space. The \emph{Vietoris-Rips filtration}
  \begin{equation}\Rips(X,d) \colon \R^{\geq 0} \to \Simp
  \end{equation} is defined as follows. For each \(r \geq 0\), a
  non-empty subset \(\sigma \subseteq X\) is a simplex in
  \(\Rips(X,d)_r\) if and only if the pairwise distances between its
  vertices are at most \(r\):
  \begin{equation}
    \sigma \in \Rips(X,d)_r \iff d(x, y) \leq r \text{ for all pairs
    } x, y \in \sigma.
  \end{equation}
  When the underlying metric \(d\) is unambiguous we simply write
  \(\Rips(X)\) in place of \(\Rips(X,d)\).
\end{definition}

Combining Definitions \ref{def:sublevel} and \ref{def:vietoris-rips}
yields our first example of a bifiltration.

\begin{definition}[Function-Rips filtration]\label{def:functionrips}
  Let \((X, d)\) be a finite metric space and \(P\) a poset. Given a
  \(P\)-valued function \(f \colon X \to P\), the \emph{\(f\)-Rips filtration}
  \begin{equation}\functionrips(X, f) \colon P \times \R^{\geq 0} \to \Simp
  \end{equation} is defined by setting
  \begin{equation}
    \functionrips(X, f)_{(x, r)} = \Rips\left(f^{-1}\left(\{y \in P :
    y \leq x \}\right)\right)_r.
  \end{equation}
\end{definition}

In other words, for each element \(x\) of the poset \(P\) we have a
Vietoris-Rips filtration built on the sublevel filtration
\(\sublevel(f)_x\). When \(P\) is a total order this yields the
promised bifiltration.

In Definition~\ref{def:sublevel} we made a choice to filter `up' by
considering the inverse images of sets of the form \(\{y \in P : y
\leq x\}\). One could also choose to filter `down' by setting
\(\superlevel(f)_x = f^{-1}\left(\{z \in P : z \geq x\}\right)\) to
obtain the \emph{superlevel filtration}. When \(P\) is a total order,
it is possible to avoid making this choice by introducing an extra parameter.

For a total order \(T\), write \(\Int(T)\) for the set of non-empty
closed intervals in \(T\). Note that \(\Int(T)\) can be realized as a
subposet of \(T^\op \times T\) by sending an interval \([a,b] \in
\Int(T)\) to its endpoints \((a,b) \in T^\op \times T,\) since \([a,
b] \subseteq [a', b']\) if and only if \(a \geq a'\) and \(b \leq b'.\)

\begin{definition}[Interlevel bifiltration]
  Let \(X\) be a topological space and \(f \colon X \to T\) a
  function taking values in the total order \(T\). The
  \emph{interlevel filtration}
  \begin{equation}\interlevel(f) \colon \Int(T) \to \Top
  \end{equation} is given by
  \begin{equation}
    \interlevel(f)_I = f^{-1}(I).
  \end{equation}
\end{definition}

Note that if \(f\) is bounded then the interlevel filtration
\(\interlevel(f)\) contains both the sublevel filtration
\(\sublevel(f)\) and the superlevel filtration \(\superlevel(f)\) as
single-parameter slices. The persistence of interlevel filtrations
has been studied in detail in other work~\cite{dey2007Stability,
bendich2013homology}.

As in Definition~\ref{def:functionrips}, in the case that \(X\) is a
finite metric space we can augment the interlevel filtration with an
extra parameter by constructing a Rips filtration at each point.

\begin{definition}
  [Interlevel-Rips trifiltration]\label{def:interlevel-rips-full}
  Let \((X,d)\) be a metric space and \(f \colon X \to T\) a function
  taking values in the total order \(T\). Assume further that
  \(f^{-1}(I)\) is finite for every interval \(I \in \Int(T)\). The
  \emph{Interlevel-Rips filtration}
  \begin{equation}
    \interlevelrips(X,f ) \colon \Int(T) \times \R^{\geq 0} \to \Simp
  \end{equation}
  is defined by setting
  \begin{equation}
    \interlevelrips(X,f)_{(I,r)} = \Rips\left(f^{-1}(I)\right)_r.
  \end{equation}
\end{definition}

In the case of time-varying data, the function \(f\) can be seen as
prescribing a time label for each point in \(X.\) Of interest in this
work is the case of time-varying point clouds. A time-varying point
cloud is a finite set \(Y\) equipped with a family \(\{\gamma_t
\colon Y \to M\}_{t \in T}\) of embeddings into some ambient metric
space \(M\). One can construct an Interlevel-Rips filtration from
these data by considering the label \(f\) on the disjoint union \(X =
\bigsqcup_{t \in T} \gamma_t(Y)\) that satisfies \(f(\gamma_t(x)) =
t.\) However, the constructed simplicial complexes will grow very
large as the number of time steps \(n\) increases.

As an alternative, we can note that such time-varying point clouds
have the structure of a DMS as considered in the thesis of
Kim~\cite{kim2020Persistent}. In this context, a \emph{DMS}
consists of an underlying set \(X\) along with a family
\(\{d_t\}_{t\in T}\) of (pseudo) metrics on \(X.\) In the case of
time-varying point clouds the metric \(d_t\) is the metric induced by
the embedding \(\gamma_t\). Kim also introduced a simpler version of
the Interlevel-Rips filtration for the case of DMS:
\begin{definition}[spatiotemporal-Rips
  trifiltration]\label{def:interlevel-rips}
  Let \(\left( X, \{d_t\}_{t \in T}\right) \) be a DMS with
  finite underlying set \(X\). The \emph{spatiotemporal-Rips filtration}
  \begin{equation}
    \dmsfiltration(X) \colon \Int(T) \times \R^{\geq0} \to \Simp
  \end{equation}
  of the space \(X\) is defined by setting
  \begin{equation}
    \dmsfiltration(X)_{(I, r)} = \Rips(X, d_I)_r
  \end{equation}
  where the Rips filtration is taken with the metric \(d_I(x,y)
  \coloneqq \inf_{i \in I} d_i(x,y)\).
\end{definition}

\begin{remark}
  For each \(t \in T\) we have \(\Rips^{\updownarrow}(X)_{(\{t\}, r)}
  = \Rips(X, d_t)_r\), so the spatiotemporal-Rips filtration
  contains all of the Vietoris-Rips filtrations at each instantaneous
  point in time.
\end{remark}

Recall that in
algebraic topology, degree~\(n\) simplicial homology with
coefficients in the field \(k\)
is a functor \(H_n \colon \Simp \to \Vect_k \). Given
a \(P\)-filtration \(F \colon (P,\leq) \to \Simp \), composing with
\(H_n\) yields a
functor \(H_n \circ F \colon (P,\leq) \to \Vect_k\) which stores all
the information about the homology of the filtration. We call this
functor the \emph{persistent homology} of \(F,\) and it is the
fundamental object of study in much of topological data analysis.

We will now restrict our attention to multifiltrations \(F\) over
\(\Z^r\) equipped with the product order as in \eqref{eq:productorder}.
In this case, it turns out that the persistent homology \(H_n \circ F
\colon \Z^r \to \Vect_k\) has the structure of a graded module over
the polynomial ring
\(\mathcal{R} \coloneqq k[x_1, \dots, x_r].\)

\begin{definition}\label{def:persmod}
  An \(\Ring\)-module \(A\) is said to be \emph{\(\Z^r\)-graded} if it
  is equipped with a vector space decomposition
  \begin{equation}
    A = \bigoplus_{v \in \Z^r} A_v
  \end{equation}
  satisfying \(x^w \cdot A_v \subseteq A_{v + w}\)
  for any \(v \in \Z^r\) and \(w \in \N^r\). A finitely generated
  \(\Z^r\)-graded \(\Ring\)-module is called an
  \emph{\(r\)-parameter persistence module.}
\end{definition}

\begin{remark}\label{rem:freepersmod}
  Note that \(\Ring\) itself has a persistence module structure given
  by the grading
  \(\Ring_v \coloneqq \{\lambda x^v : \lambda \in k\}.\)
\end{remark}

A module homomorphism \(\phi \colon A \to B\) between graded modules
is \emph{graded} if \(\phi(A_v) \subseteq B_v\) for each \(v \in \Z^r.\)
The \(r\)-parameter persistence modules equipped with graded
homomorphisms form an Abelian category \(\PersMod_r\).  It can be
checked that there is an equivalence
of categories
between the category of persistence modules and the category of
finite persistent homology functors over
\(\Z^r\)~\cite{Carlsson2009ThePersistence}. Therefore, to
understand the persistent homology \(H_n \circ F\) of an
\(r\)-parameter filtration
\(F \colon \Z^r \to \Simp\) it suffices to understand the
structure of the corresponding persistence module.

\begin{remark}
  Note that restricting to filtrations over \(\Z^r\) is not as
  restrictive as it would seem. In practice one can restrict to the
  critical points of an \(\R\)-parameter to obtain a
  \(\Z\)-parameter. A common pattern is to first restrict a
  filtration to its critical points, perform computations over
  \(\Z^r\), and then re-parameterize to return to the original parameter space.
\end{remark}

Let \(A\) be an \(r\)-parameter persistence module. An element
\(a \in A\) is called \emph{homogeneous} if \(a \in A_v\) for some
\(v \in \Z^r\), and we write \(\grade(a) = v\) for the \emph{grade} of
\(a\). If \(a_1, \dots, a_n\) are homogeneous elements of \(A\) then
we write \(\langle a_1, \dots, a_n \rangle \) for the submodule of
\(A\) that they generate. Note that this submodule inherits the
structure of a persistence module from \(A\).

If \(A\) is a persistence module then, for any \(w \in \Z^r,\) the
\emph{shift of \(A\) by \(w\)} is the module \(A(w) \coloneqq A\) with
the updated grading
\begin{equation}
  A(w)_v = A_{v + w}.
\end{equation}

We say a persistence module \(A\) is \emph{free} if there exist grades
\(w_1, \dots, w_n \in \Z^r\) such that
\begin{equation}\label{eq:freemodule}
  A \cong \Ring(w_1, \dots, w_n) \coloneqq \bigoplus_{i=1}^n \Ring(-w_i)
\end{equation}
where each \(\Ring(-w_i)\) is a shift of the ring \(\Ring\) considered
as a persistence module as in Remark~\ref{rem:freepersmod}.
A minimal homogeneous generating set for a free
persistence module is called a \emph{basis}. It can be shown that
every basis for a given free persistence module \(A\) has the same
cardinality, which we call the \emph{rank} of \(A\). Note that
\(\rank \left(\Ring(w_1, \dots, w_n)\right) = n\).

Let \(A\) be a free persistence module with an ordered basis
\(\{a_1, \dots, a_n\}\). Every element \(a\) of \(A\) has a unique
representation as a linear combination of shifts of the basis
elements:
\begin{equation}\label{eq:coeff-vector}
  a = \sum_{i=1}^n c_i x^{\grade(a) - \grade(a_i)} a_i.
\end{equation}
Note that in the case \(\grade(a_i) \not\leq \grade(a)\) we will have
\(c_i=0\). The \emph{pivot} of \(a\) with respect to the basis is
\(\piv(a) \coloneqq \max \{ 1 \leq i \leq n : c_i \neq 0 \} \).

The \emph{coefficient vector \(c(a) \in k^n\)} of \(a\) is the column
vector \(c(a) \coloneqq (c_1, \dots, c_n)\).
Suppose \(B\) is another free persistence module with a corresponding
ordered basis \(\{b_1, \dots, b_m\}\). Consider a graded homomorphism
\(\varphi \colon A \to B\). We can represent \(\varphi\) with an \(m \times n\)
matrix \([\varphi]\) defined such that its \(j\)th column
\([\varphi]_j\) is given
by \(c(\varphi(a_j))\).

\subsubsection{Invariants and presentations}

The aim of this section is to introduce some of the various
representations for (multiparameter) persistence modules that are
common in the literature. We will begin with the well-known barcode
decomposition~\cite{Zomorodian2005ComputingHomology} for
single-parameter persistence, and the related rank invariant which
generalizes to arbitrary parameters. We will then see the persistence
landscape, a vectorized invariant introduced by
Bubenik~\cite{bubenik2015Statistical} in the single-parameter case
and generalized to multiple parameters by
Vipond~\cite{vipond2020Multiparameter}. Finally, we will define
minimal presentations of persistence modules, which form the basis
for our contributions in this work.

Setting \(r=1\) in Definition~\ref{def:persmod} yields the special
case of \emph{single-parameter persistence}. A \(1\)-parameter
persistence module is a finitely generated graded module over the PID
\(k[x]\). The classical structure theorem for these modules yields a
decomposition
\begin{equation}\label{eq:barcode}A = \bigoplus_{I \in \barcode(A)} k_I
\end{equation} of \(A\) as a direct sum of interval modules
parameterized by a uniquely determined multiset of intervals
\(\barcode(A)\) known as the \emph{barcode} of
\(A\)~\cite{Zomorodian2005ComputingHomology}. The barcode can
equivalently be represented by the set of pairs of each interval's
left and right endpoints, known as the \emph{birth} and \emph{death}
scales respectively. This set is known as the \emph{persistence
diagram} of \(A\) and can be visualized as a collection of points in
\(\Z^2 \subset \R^2.\)

When \(r > 1,\) \(r\)-parameter persistence modules admit no complete
discrete invariant analogous to the
barcode~\cite{Carlsson2009ThePersistence}. This can be viewed as a
consequence of Gabriel's theorem in quiver representation theory
(see~\cite{botnan2022Introduction}). Nevertheless, it is possible to
construct incomplete invariants that capture information about the
module. The most immediate of these is the rank invariant:

\begin{definition}
  Let \(A\) be an \(r\)-parameter persistence module. The \emph{rank
  invariant} of \(A\) is the function \(\rho \colon \Z^r \times \Z^r
  \to \N\) given by
  \begin{equation}
    \rho(v, w) =
    \begin{cases} \rank ( A_v \xrightarrow{x^{w-v}} A_w) & \text{if
      \(v \leq w\),} \\ 0 & \text{otherwise.}
    \end{cases}
  \end{equation}
  In other words, \(\rho\) records the ranks of the module actions
  between each pair of homogeneous parts of \(A.\)
\end{definition}

When \(r=1\) the rank invariant is in fact complete. However, it is
simple to construct examples for \(r \geq 2\) which show that it is
incomplete, \ie that there are two non-isomorphic \(r\)-parameter
persistence modules which have the same rank invariant.
Figure~\ref{fig:2-param-rank-invariant} shows two filtrations whose
homology modules provide such an example.
\usetikzlibrary{arrows}

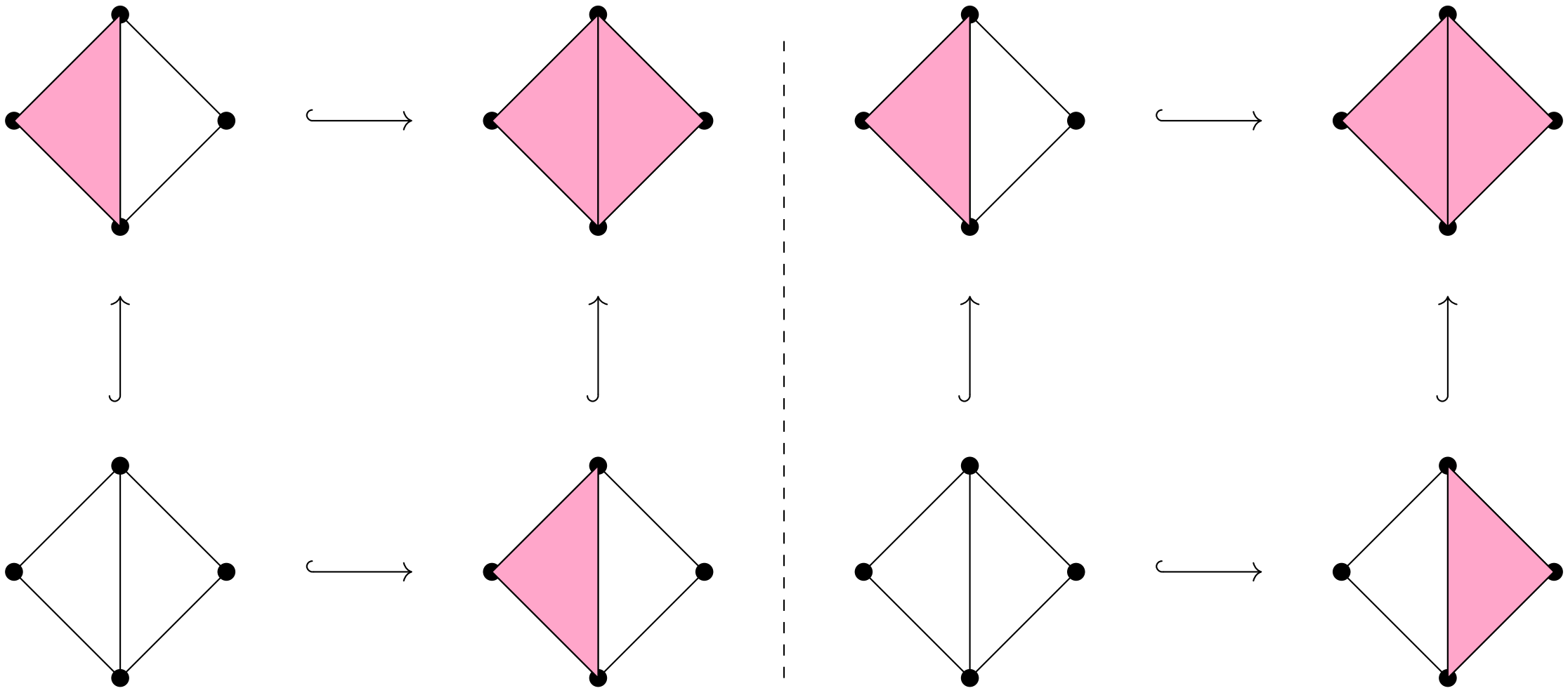
\begin{figure}
  \begin{center}
    \begin{tikzpicture}[scale=1.0]
      \definecolor{britpoppink}{HTML}{FE4C95}
      \tikzstyle{point}=[circle,thick,draw=black,fill=black,inner
      sep=0pt,minimum width=4pt,minimum height=4pt]
      \begin{scope}[xshift=0cm]
        \node (a)[point] at (0,0) {};
        \node (b)[point] at (-1,1) {};
        \node (c)[point] at (1,1) {};
        \node (d)[point] at (0,2) {};
        \draw (a.center) -- (b.center);
        \draw (b.center) -- (d.center);
        \draw (a.center) -- (c.center);
        \draw (c.center) -- (d.center);
        \draw (a.center) -- (d.center);
        \draw [right hook->] (1.75,1.0) -- (2.75,1.0);
        \draw [right hook->] (0,2.6) -- (0,3.6);
      \end{scope}

      \begin{scope}[xshift=4.5cm]
        \node (a)[point] at (0,0) {};
        \node (b)[point] at (-1,1) {};
        \node (c)[point] at (1,1) {};
        \node (d)[point] at (0,2) {};
        \draw (a.center) -- (b.center);
        \draw (b.center) -- (d.center);
        \draw (a.center) -- (c.center);
        \draw (c.center) -- (d.center);
        \draw (a.center) -- (d.center);
        \draw[fill=britpoppink!50] (a.center) --   (b.center) --
        (d.center) -- cycle;
        \draw [right hook->] (0,2.6) -- (0,3.6);
      \end{scope}

      \begin{scope}[xshift=0cm, yshift=4.25cm]
        \node (a)[point] at (0,0) {};
        \node (b)[point] at (-1,1) {};
        \node (c)[point] at (1,1) {};
        \node (d)[point] at (0,2) {};
        \draw (a.center) -- (b.center);
        \draw (b.center) -- (d.center);
        \draw (a.center) -- (c.center);
        \draw (c.center) -- (d.center);
        \draw (a.center) -- (d.center);
        \draw[fill=britpoppink!50] (a.center) --   (b.center) --
        (d.center) -- cycle;
        \draw [right hook->] (1.75,1.0) -- (2.75,1.0);
      \end{scope}

      \begin{scope}[xshift=4.5cm, yshift=4.25cm]
        \node (a)[point] at (0,0) {};
        \node (b)[point] at (-1,1) {};
        \node (c)[point] at (1,1) {};
        \node (d)[point] at (0,2) {};
        \draw (a.center) -- (b.center);
        \draw (b.center) -- (d.center);
        \draw (a.center) -- (c.center);
        \draw (c.center) -- (d.center);
        \draw (a.center) -- (d.center);
        \draw[fill=britpoppink!50] (a.center) --   (b.center) --
        (d.center) -- cycle;
        \draw[fill=britpoppink!50] (a.center) --   (c.center) --
        (d.center) -- cycle;
      \end{scope}

      \begin{scope}[xshift=8cm]
        \node (a)[point] at (0,0) {};
        \node (b)[point] at (-1,1) {};
        \node (c)[point] at (1,1) {};
        \node (d)[point] at (0,2) {};
        \draw (a.center) -- (b.center);
        \draw (b.center) -- (d.center);
        \draw (a.center) -- (c.center);
        \draw (c.center) -- (d.center);
        \draw (a.center) -- (d.center);
        \draw [right hook->] (1.75,1.0) -- (2.75,1.0);
        \draw [right hook->] (0,2.6) -- (0,3.6);
      \end{scope}

      \begin{scope}[xshift=12.5cm]
        \node (a)[point] at (0,0) {};
        \node (b)[point] at (-1,1) {};
        \node (c)[point] at (1,1) {};
        \node (d)[point] at (0,2) {};
        \draw (a.center) -- (b.center);
        \draw (b.center) -- (d.center);
        \draw (a.center) -- (c.center);
        \draw (c.center) -- (d.center);
        \draw (a.center) -- (d.center);
        \draw[fill=britpoppink!50] (a.center) --   (c.center) --
        (d.center) -- cycle;
        \draw [right hook->] (0,2.6) -- (0,3.6);
      \end{scope}

      \begin{scope}[xshift=8cm, yshift=4.25cm]
        \node (a)[point] at (0,0) {};
        \node (b)[point] at (-1,1) {};
        \node (c)[point] at (1,1) {};
        \node (d)[point] at (0,2) {};
        \draw (a.center) -- (b.center);
        \draw (b.center) -- (d.center);
        \draw (a.center) -- (c.center);
        \draw (c.center) -- (d.center);
        \draw (a.center) -- (d.center);
        \draw[fill=britpoppink!50] (a.center) --   (b.center) --
        (d.center) -- cycle;
        \draw [right hook->] (1.75,1.0) -- (2.75,1.0);
      \end{scope}

      \begin{scope}[xshift=12.5cm, yshift=4.25cm]
        \node (a)[point] at (0,0) {};
        \node (b)[point] at (-1,1) {};
        \node (c)[point] at (1,1) {};
        \node (d)[point] at (0,2) {};
        \draw (a.center) -- (b.center);
        \draw (b.center) -- (d.center);
        \draw (a.center) -- (c.center);
        \draw (c.center) -- (d.center);
        \draw (a.center) -- (d.center);
        \draw[fill=britpoppink!50] (a.center) --   (b.center) --
        (d.center) -- cycle;
        \draw[fill=britpoppink!50] (a.center) --   (c.center) --
        (d.center) -- cycle;
      \end{scope}

      \draw[dashed] (6.25,0) -- (6.25,6);

    \end{tikzpicture}
  \end{center}
  \caption{Two bifiltrations which give rise to non-isomorphic
  persistence modules with the same rank invariant.}
  \label{fig:2-param-rank-invariant}
\end{figure}

For applications in data science, and especially for machine
learning, it is preferable for a topological summary to have a vector
structure. There exist a number of different vector invariants of
persistence modules, but the one of interest to us here is the
\emph{persistence landscape} introduced by Bubenik in the
single-parameter case~\cite{bubenik2015Statistical} and extended to
the multiparameter case by Vipond~\cite{vipond2020Multiparameter}.

\begin{definition}\label{def:landscape}
  Let \(A\) be an \(r\)-parameter persistence module and choose a
  non-zero vector \(e \in \N^r\). The
  \emph{persistence landscape of \(A\) with parameter \(e\)} is the function
  \(\lambda^{(e)} \colon \N \times \Z^r \to \R\) defined by
  \begin{equation}
    \lambda^{(e)}(k, v) \coloneqq \sup\{ t \in \N : \rho(v - te, v +
    te) \geq k \}
  \end{equation}
  where the supremum of the empty set is taken to be \(0\).
\end{definition}

In practice we will be working with \(\R^r\)-indexed filtrations, and
so we would like a definition of persistence landscapes which shares
this parameterization:
\begin{definition}\label{def:landscape-cnts}
  Let \(X \colon \R^r \to \Vect_\R\) be a finite persistent homology
  functor and choose a non-zero vector \(e \in \R_{\geq 0}^r\). The
  \emph{persistence landscape of \(X\) with parameter \(e\)} is the function
  \(\lambda^{(e)} \colon \N \times \R^r \to \R\) defined by
  \begin{equation}
    \lambda^{(e)}(k, v) \coloneqq \sup\{ t \geq 0 : \rho(v - te, v +
    te) \geq k \}
  \end{equation}
  where the supremum of the empty set is taken to be \(0\).
\end{definition}
Note that if we use the equivalence of categories between persistence
modules and finite persistent homology functors to embed a
persistence module into a functor \(\R^r \to \Vect_\R\) then the two
definitions agree.

Setting \(e = (1, 1, \dots, 1)\) recovers the standard landscape as
defined by Vipond, which we will refer to as the \emph{diagonal
landscape.} We will take the diagonal direction to be implicit if a
direction is not made explicit.
In the single-parameter case, the persistence landscape (setting \(e
= 1\)) is equivalent to the barcode, and therefore a complete
invariant of the module~\cite{betthauser2022Graded}.

Since persistence landscapes live in the vector space of functionals
\(\N \times \R^r \to \R\) they can be summed pointwise to obtain new
functionals. In particular, if \(\lambda_1, \dots, \lambda_n\) are a
finite collection of persistence landscapes then we define the
\emph{average landscape} \(\overline{\lambda} \colon \N \times \R^r
\to \R\) to be the mean
\begin{equation} 
\overline{\lambda} = \frac{1}{n}\sum_{i=1}^n\lambda_i.
\end{equation} 
Note that \(\overline{\lambda}\) may not arise as the
persistence landscape of a persistence module, but we will still
refer to it as a persistence landscape.

The following basic properties of persistence landscapes are worth
noting~\cite[Lemma 20]{vipond2020Multiparameter}.
\begin{proposition}\label{prop:landscapeprops}
  A persistence landscape \(\lambda\) enjoys the following properties:
  \begin{enumerate}
    \item \(\lambda(k, v) \geq 0\) for all \(k \geq 1\) and grades \(v\);
    \item \(\lambda(k, v) \geq \lambda(k+1, v)\) for all \(k \geq 1\)
      and grades \(v\);
    \item \(\lambda(k, v)\) is \(1\)-Lipschitz in \(v\) if
      \(\lambda\) has real-valued parameters.
  \end{enumerate}
\end{proposition}

\subsubsection{Minimal presentations}

Here we summarize commutative algebra preliminaries on
resolutions and presentations of persistence modules. We refer the
reader to
\cite{eisenbud1995Commutative,Peeva2011GradeddSyzygies} for a
more general treatment of resolutions of modules in commutative
algebra, and to~\cite{botnan2022Introduction} for more on the
special case of persistence modules which we study here.
\begin{definition}
  A \emph{(free) resolution} of a persistence module \(A\) is an
  exact sequence
  \begin{equation}
    \boldsymbol{F}: \quad \cdots \to P_k \to \cdots \to P_0 \to A \to 0,
  \end{equation}
  where \(P_i\) are free persistence modules. A \emph{(free) presentation} of a
  persistence module \(A\) is an exact sequence
  \begin{equation}\label{eq:presentation}
    P_1 \to P_0 \to A \to 0,
  \end{equation}
  where \(P_1\) and \(P_0\) are free persistence modules.
  A resolution of the form
  \begin{equation}
    \cdots \to 0 \to P \xrightarrow{\id} P \to 0,
  \end{equation}
  where \(\id\) is the identity map on \(P\), is called a \emph{trivial
  resolution}. Similarly a presentation of the form
  \begin{equation}
    P \oplus P \xrightarrow{\id \oplus 0} P \to 0,
  \end{equation}
  is called a \emph{trivial presentation}.  A resolution
  $\boldsymbol{F}$ of a persistence module \(A\) is called
  \emph{minimal} if every resolution of \(A\) is a direct sum of
  $\boldsymbol{F}$ and a trivial resolution.
\end{definition}

\begin{theorem}[Theorem 7.5, \cite{Peeva2011GradeddSyzygies}]
  \label{thm:minimalresolutionexists}
  Every persistence module has a minimal free
  resolution. Moreover, the minimal resolution is unique up to isomorphism.
\end{theorem}

Although they encode all of the information in the persistence
module, minimal presentations are not necessarily unique. They
therefore do not provide an analogy to the barcode decomposition
given in \eqref{eq:barcode}. However, they do provide compact
representations from which other invariants such as the rank
invariant and the persistence landscape can be computed. 

In this work, we are interested in presentations for homology
modules as opposed to persistence modules in full generality. In
particular, if \(F\) is an \(r\)-parameter filtration then there is a
chain complex
of persistence modules
\begin{equation}
  \dots \to  C_{n+1}F \xrightarrow{\partial_{n+1}} C_n F
  \xrightarrow{\partial_{n}} C_{n-1}F \to \dots
\end{equation}
such that \(H \coloneqq H_nF \cong \ker \partial_n / \im \partial_{n+1}\). In
general, the chain modules \(C_i F\) may not be free. However, a now
standard construction~\cite{chacholski2017Combinatorial} can be used
to compute from this chain complex a sequence
\begin{equation}\label{eq:seq}
  C \xrightarrow{\phi} A \xrightarrow{\psi} B
\end{equation}
of free persistence modules such that \(\psi \circ \phi = 0\) and
\(H \cong \ker \psi / \im \phi\).

\subsection{\Grobner{} bases and minimal presentations} \label{sec:gbs}

\subsubsection{Computing minimal presentations}\label{sec:pres-pair}
Here we explain how to construct a minimal presentation of the
homology \(H = \ker\psi / \im\phi\), given the sequence \( C \xrightarrow{\phi} A \xrightarrow{\psi} B \) as in~\eqref{eq:seq}.

Write \(\pi \colon \ker\psi \to H\) for the quotient map. When \(r \leq 2\), \(\ker\psi\) is free by Hilbert's Syzygy Theorem~\cite{eisenbud1995Commutative}, so \(C \xrightarrow{\phi} \ker\psi \xrightarrow{\pi} H\) is already a presentation of \(H\). For \(r > 2\) this fails, since \(\ker\psi\) need not be free.

Let \(\{f_1, \dots, f_s\}\) be a minimal homogeneous generating set of \(\ker\psi\), let \(P_0 \coloneqq \Ring(\grade f_1, \dots, \grade f_s)\) as in~\eqref{eq:freemodule}, and let \(\rho_0 \colon P_0 \to \ker\psi\) send the \(i\)th basis element to \(f_i\). Elements of \(\Syz_0 \coloneqq \ker\rho_0\) are called \emph{syzygies}. Choosing a homogeneous generating set of \(\Syz_0\) in the same way gives a free module \(P_1\) and a map \(\rho_1 \colon P_1 \to P_0\) with image \(\Syz_0\), and hence a free presentation of \(\ker\psi\):

\begin{equation}\label{eq:kernel-free-presentation}
  P_1 \xrightarrow{\rho_1} P_0 \xrightarrow{\rho_0} \ker \psi \to 0.
\end{equation}

To also account for \(\im\phi\), note that since \(C\) is free and
  \(\rho_0\) is surjective, we can choose a (non-canonical) lift
\(\tilde\phi \colon C \to P_0\) with \(\rho_0 \circ \tilde\phi = \phi\).

Then \(\im(\rho_1 \oplus \tilde\phi) = \ker(\pi \circ \rho_0)\): an element of \(\ker(\pi \circ \rho_0)\) is either killed by \(\rho_0\), in which case it lies in \(\im\rho_1\), or its image under \(\rho_0\) lies in \(\im\phi\), in which case it lies in \(\im\rho_1 + \im\tilde\phi\). So \(P_1 \oplus C \xrightarrow{\rho_1 \oplus \tilde\phi} P_0 \xrightarrow{\pi\circ\rho_0} H\) is a presentation of \(H\), though in general not a minimal one. This presentation can be minimized by finding certain free submodules \(P \subseteq P_1\) and \(Q \subseteq C\) such that
\begin{equation}\label{eq:minimal-presentation}
  \begin{tikzcd}
    & {\Syz_0 + \im\phi} \\
    {P \oplus Q} && {P_0} & H.
    \arrow[from=2-1, to=1-2]
    \arrow[from=1-2, to=2-3]
    \arrow["{\pi \circ \rho_0}", two heads, from=2-3, to=2-4]
    \arrow["{\rho_1 \oplus \tilde\phi}", from=2-1, to=2-3]
  \end{tikzcd}
\end{equation}
is a minimal presentation of \(H\) factoring through
\(\Syz_0 + \im \phi\).

The key takeaway from this construction is that all you need in order
to compute a minimal presentation of a persistence module is to be
able to compute images and kernels of maps of free persistence
modules. \Grobner{} basis algorithms for this task have recently been developed~\cite{muphasa, dey2026computing}.

\subsubsection{Background on \Grobner{} bases}

We give some basic definitions of \Grobner{} bases that we will need.

\begin{definition}\label{def:gb-pers-mod}
  Let \(A\) be a free persistence module with a basis \(\{
  a_1, \dots, a_n \}\) ordered with respect to some total order \(<\). If \(B\) is a homogeneous submodule of \(A\),
  we say that a set \(G\) of homogeneous elements of \(B\) is a
  \emph{\Grobner{} basis} of \(B\) with respect to \(<\) if for every non-zero homogeneous \(b \in
  B,\) there is an element \(g \in G\) such that \(\grade(g) \leq
  \grade(b)\) and \(\piv(g) = \piv(b)\).
\end{definition}

We will also need the following order on grades:

\begin{definition}
  The \emph{colexicographical}, or \emph{colex}, order on \(\Z^r\) is
  defined as follows. We say that \(v <_{\colex} w\) if the rightmost
  non-zero entry of \(w - v\) is positive. In particular \(e_1 < e_2
  < \dots < e_r\).

\end{definition}

We will need the notion of 1-parameter slices of our parameter space.

\begin{definition}\label{def:slice}
  Let \(v = (v_1, \dots, v_r) \in \Z^r\) be a grade. Then the
  \(1\)-parameter \emph{slice} of \(v\) is
  \begin{equation}
    \slice(v_1, \dots, v_{r-1}) = \{w \in \Z^r : w_i = v_i \text{ for
    all } 1 \leq i \leq r-1 \}.
  \end{equation}
\end{definition}

In other words, the slice of \(v\) is all elements obtained from
\(v\) by only shifting the last parameter. See
\Cref{fig:slices}. 

\usetikzlibrary{shapes.misc}


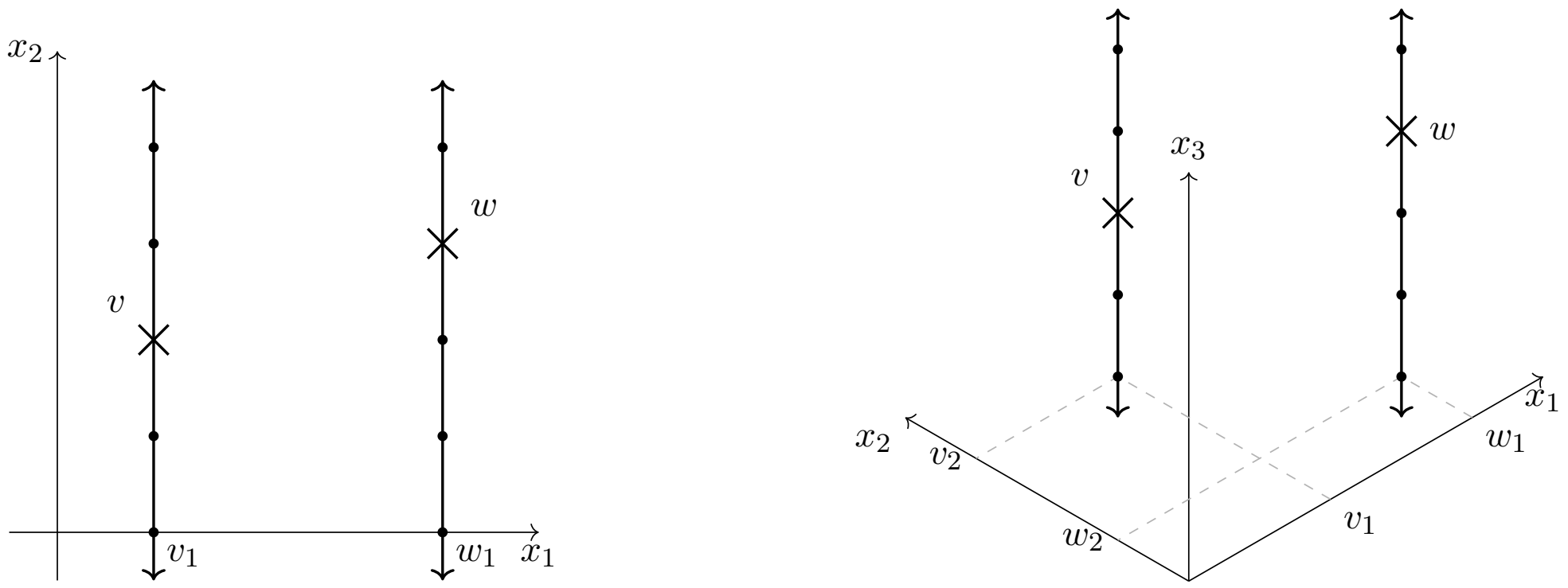
\begin{figure}[!ht]
  \centering
  \begin{subfigure}[b]{0.45\textwidth}
    \centering
    \scalebox{0.8}{\begin{tikzpicture}[
        gridpt/.style={circle, fill=black, inner sep=0pt, minimum size=3pt},
        ajpt/.style={cross out, draw=black, thick, inner sep=0pt,
        minimum size=8pt}
      ]
      \draw[->] (-0.5, 0) -- (5, 0) node[below]{$x_1$};
      \draw[->] (0, -0.5) -- (0, 5) node[left]{$x_2$};

      \draw[thick, <->] (1, -0.5) -- (1, 4.7);
      \foreach \t in {0, 1, 3, 4}
      \node[gridpt] at (1, \t) {};
      \node[ajpt, label={above left:$v$}] at (1, 2) {};
      \node[below right] at (1, 0) {$v_1$};

      \draw[thick, <->] (4, -0.5) -- (4, 4.7);
      \foreach \t in {0, 1, 2, 4}
      \node[gridpt] at (4, \t) {};
      \node[ajpt, label={above right:$w$}] at (4, 3) {};
      \node[below right] at (4, 0) {$w_1$};
    \end{tikzpicture}}
    \caption{Slices in $\mathbb{Z}^2$.}
    \label{fig:slice-2d}
  \end{subfigure}
  \hspace{0.02em}
  \begin{subfigure}[b]{0.45\textwidth}
    \centering
    \scalebox{0.8}{\begin{tikzpicture}[
        x={(0.866cm,0.5cm)},
        y={(-0.866cm,0.5cm)},
        z={(0cm,1cm)},
        scale=0.85,
        gridpt/.style={circle, fill=black, inner sep=0pt, minimum size=3pt},
        ajpt/.style={cross out, draw=black, thick, inner sep=0pt,
        minimum size=8pt}
      ]
      \draw[->] (0,0,0) -- (5,0,0) node[below]{$x_1$};
      \draw[->] (0,0,0) -- (0,4,0) node[below left]{$x_2$};
      \draw[->] (0,0,0) -- (0,0,5) node[above]{$x_3$};

      \draw[dashed, gray!60] (2, 0, 0) -- (2, 3, 0) -- (0, 3, 0);
      \draw[thick, <->] (2, 3, -0.5) -- (2, 3, 4.5);
      \foreach \t in {0, 1, 3, 4}
      \node[gridpt] at (2, 3, \t) {};
      \node[ajpt, label={above left:$v$}] at (2, 3, 2) {};
      \node[below right] at (2, 0, 0) {$v_1$};
      \node[left]        at (0, 3, 0) {$v_2$};

      \draw[dashed, gray!60] (4, 0, 0) -- (4, 1, 0) -- (0, 1, 0);
      \draw[thick, <->] (4, 1, -0.5) -- (4, 1, 4.5);
      \foreach \t in {0, 1, 2, 4}
      \node[gridpt] at (4, 1, \t) {};
      \node[ajpt, label={right:$w$}] at (4, 1, 3) {};
      \node[below right] at (4, 0, 0) {$w_1$};
      \node[left]        at (0, 1, 0) {$w_2$};
    \end{tikzpicture}}
    \caption{Slices in $\mathbb{Z}^3$.}
    \label{fig:slice-3d}
  \end{subfigure}
  \caption[Schematics of slices in \(\Z^2\) and
  \(\Z^3\)]{The slices of two grades $v, w \in
      \mathbb{Z}^r$ when (a) \(r=2\) and (b) \(r=3\). The slice of a
      grade is the set of all grades obtained by varying its last
  parameter value (\Cref{def:slice}).}
  \label{fig:slices}
\end{figure}

\subsection{The sparse representation for computing the rank invariant} \label{sec:sparserep}

In this section, we will describe a \emph{sparse representation} of
an $r$-parameter persistence
module which allows for quick computation of its rank invariant (in
certain directions) given access to a minimal presentation and a
\Grobner{} basis of its relations. Recall from
\Cref{def:landscape} that the $k$th persistence landscape
of $H$ in the direction \(e \in \N^r\) can be evaluated at the grade
\(v\) by the following
expression:
\begin{equation}\label{eq:landscape}
  \lambda^{(e)}_k(v) \coloneqq \sup\{ t \in \N : \rho(v - te, v + te) \geq k \}
\end{equation}
where \(\rho\) is the rank invariant of \(H.\)
We will show that given this sparse representation for \(H\), if
\(e_r\) is the standard unit vector in the \(r\)-th parameter then
the rank invariant $\rho(v, v+te_r)$ can be evaluated as a set
difference rather than a matrix rank computation. The
upshot of these results is that we can then compute the persistence
landscape of \(H\) while sidestepping repeated matrix rank computations.

We will first show how to use a \Grobner{} basis of the relations of a presentation to
enable fast computation of the rank invariant in a certain direction.
Then, we will present an algorithm to efficiently compute persistence
landscapes.

\subsubsection{Computing the rank invariant}
Recall from \Cref{sec:pres-pair} that given a sequence of free
persistence modules
\begin{equation}
  C \xrightarrow{\phi} A \xrightarrow{\psi} B
\end{equation} satisfying \(\psi \circ \phi = 0\), we can construct a
minimal presentation for \(H = \ker \psi / \im \phi\) with the
following structure:
\begin{equation}
  \begin{tikzcd}
    & {\Syz_0 + \im \phi} \\
    {P \oplus Q} && {P_0} & H.
    \arrow[two heads, from=2-1, to=1-2]
    \arrow[hook, from=1-2, to=2-3]
    \arrow["{\pi \circ \rho_0}", two heads, from=2-3, to=2-4]
    \arrow["{\rho_1 \oplus \tilde \phi}", from=2-1, to=2-3]
  \end{tikzcd}
\end{equation}

Let \(Z = \{z_1, \dots, z_n\}\) be a basis for \(P_0\) in colexicographical order, and suppose \(G\) is a \Grobner{} basis for the image of the map \(\rho_1 \oplus \tilde \phi\) with respect to \(<_{\colex}\). We say that a generator \(z_i\) is \emph{active} at a grade \(v\) if \(\grade(z_i) \leq v\).

We can partition the \Grobner{} basis \(G\) according to pivots by
setting \(S_i \coloneqq \{g \in G : \piv(g) = i\},\)
as in the following example:

\begin{equation}
  \begin{tikzpicture}[baseline=(current bounding box.center),
      x=9mm, y=9mm,
      every node/.style={font=\small},
      piv/.style={draw, circle, inner sep=0.5pt, line width=0.8pt},
      zero/.style={inner sep=1pt, text=gray!65}
    ]
    \foreach \i in {1,...,5}
    \node[anchor=east] at (0.3,-\i) {$z_{\i}$};
    \foreach \j/\name in {1/g_1,2/g_2,3/g_3,4/g_4,5/g_5,6/g_6}
    \node at (\j,-0.2) {$\name$};

    \node at (1,-1) {$\ast$};
    \node[piv, fill=blue!25] at (1,-2) {$\ast$};
    \foreach \i in {3,4,5} \node[zero] at (1,-\i) {$0$};
    \foreach \i in {1,2,3,4} \node at (2,-\i) {$\ast$};
    \node[piv, fill=orange!35] at (2,-5) {$\ast$};
    \node at (3,-1) {$\ast$};
    \node[piv, fill=blue!25] at (3,-2) {$\ast$};
    \foreach \i in {3,4,5} \node[zero] at (3,-\i) {$0$};
    \node at (4,-1) {$\ast$};
    \node at (4,-2) {$\ast$};
    \node[piv, fill=teal!30] at (4,-3) {$\ast$};
    \foreach \i in {4,5} \node[zero] at (4,-\i) {$0$};
    \foreach \i in {1,2,3,4} \node at (5,-\i) {$\ast$};
    \node[piv, fill=orange!35] at (5,-5) {$\ast$};
    \foreach \i in {1,2,3,4} \node at (6,-\i) {$\ast$};
    \node[piv, fill=orange!35] at (6,-5) {$\ast$};

    \draw[line width=0.6pt]
    (0.65,-0.65) -- (0.5,-0.65) -- (0.5,-5.5) -- (0.65,-5.5);
    \draw[line width=0.6pt]
    (6.35,-0.65) -- (6.5,-0.65) -- (6.5,-5.5) -- (6.35,-5.5);

    \node[anchor=west, text=gray!60]         at (6.8,-1) {$S_1 = \varnothing$};
    \node[anchor=west, text=blue!55!black]   at (6.8,-2) {$S_2 = \{g_1, g_3\}$};
    \node[anchor=west, text=teal!50!black]   at (6.8,-3) {$S_3 = \{g_4\}$};
    \node[anchor=west, text=gray!60]         at (6.8,-4) {$S_4 = \varnothing$};
    \node[anchor=west, text=orange!65!black] at (6.8,-5) {$S_5 =
    \{g_2,g_5,g_6\}$};
    \path (0,-5.8) ;
  \end{tikzpicture}
\end{equation}

Intuitively we will think of the elements of \(S_i\) as `killing' the
generator \(z_i\) \emph{in the direction of the last parameter}. This
is what will allow us to efficiently compute the rank
invariant, as we will see in the example to follow.

\begin{theorem}\label{thm:rankinv} Let \(Z\) be a colexicographically ordered basis for \(P_0\), and let \(G\) be a \Grobner{} basis of \(\im(\rho_1 \oplus \tilde\phi)\) with respect to \(<_{\colex}\).
  Take $v\in \N^{r-1}$ and consider $w, w'\in \Slice(v_1, \dots,
  v_{r-1})$ such that $w \leq w'$. Then the rank invariant $\rho(w,
  w')$ of $H$ is equal to
  the number of $z_i\in Z$ satisfying:
  \begin{equation}\label{eq:landscapecriterion}
    \grade(z_i)\leq w \text{ and } \#\{ g\in S_i \mid \grade(g) \leq w'
    \} = 0.
  \end{equation}
\end{theorem}
\begin{proof}

The rank \(\rho(w, w')\) is the dimension of the subspace spanned by the images in \(H_{w'}\) of the generators which are active at \(w\). This dimension is the number of generators active at \(w\), minus the dimension of the space of relations in \(\im(\rho_1 \oplus \tilde\phi)_{w'}\) that involve only those generators.

We claim that if the pivot \(z_i\) of a relation \(g \in \im(\rho_1 \oplus \tilde\phi)_{w'}\) is active at \(w\), then every other generator that \(g\) involves is also active at \(w\). To see this, note that every generator \(z_j\) involved in \(g\) has \(j \leq i\) and is active at \(w'\). Moreover, since generators are in colex order and \(j \leq i\), we have that \(\grade(z_j)_r \leq \grade(z_i)_r \leq w_r\). Now note that \(w\) and \(w'\) differ only in their final coordinate, from which it follows that \(z_j\) is active at \(w\).

Now, since \(G\) is a \Grobner{} basis, the pivots of \(\im(\rho_1 \oplus \tilde\phi)_{w'}\) are the pivots of the \(g \in G\) with \(\grade(g) \leq w'\). By the previous paragraph, the pivots of the relations involving only generators active at \(w\) are therefore precisely those \(z_i\) active at \(w\) for which some \(g \in S_i\) has \(\grade(g) \leq w'\). The theorem statement then follows from the fact that the dimension of a space of relations is precisely the number of its pivots.

\end{proof}

\usetikzlibrary{shapes.misc, positioning, arrows.meta}
\tikzset{
  gen/.style={circle, fill=white, draw=black,
  inner sep=1.7pt, line width=0.6pt},
  gencontrib/.style={circle, fill=black, inner sep=1.9pt},
  genkilled/.style={circle, fill=white, draw=red!65!black,
  inner sep=1.7pt, line width=1pt},
  syz/.style={cross out, draw=gray!55, thin,
  minimum size=4.5pt, inner sep=0pt},
  syzsolid/.style={cross out, draw=black, thin,
  minimum size=4.5pt, inner sep=0pt},
  syzactive/.style={cross out, draw=red!65!black, thick,
  minimum size=5pt, inner sep=0pt},
  assign/.style={gray!50, dashed, thin},
  assignsolid/.style={black, dashed, thin},
  assignblock/.style={red!65!black, semithick, line cap=round},
  threshold/.style={gray!65!black, thin},
  slice/.style={gray!55, thin, dash pattern=on 2pt off 2pt},
  vregion/.style={fill=gray!15},
  vwarrow/.style={->, semithick, >={Stealth[length=4pt, width=3pt]}, black},
  legendbox/.style={rounded corners=2pt, draw=gray!55, thin, fill=white},
  legendtext/.style={font=\scriptsize, anchor=west, inner sep=0pt}
}

\newcommand{\pivotmatrix}{%
  \begin{tikzpicture}[
      baseline=(current bounding box.center),
      x=9mm, y=9mm,
      every node/.style={font=\small},
      piv/.style={draw, circle, inner sep=0.5pt, line width=0.8pt},
      zero/.style={inner sep=1pt, text=gray!65}
    ]
    \foreach \i in {1,2,3}
    \node[anchor=east] at (0.3,-\i) {$z_{\i}$};
    \foreach \j/\name in {1/g_1,2/g_2,3/g_3,4/g_4,5/g_5}
    \node at (\j,-0.2) {$\name$};

    \node[piv, fill=blue!25] at (1,-1) {$\ast$};
    \foreach \i in {2,3} \node[zero] at (1,-\i) {$0$};
    \node[piv, fill=blue!25] at (2,-1) {$\ast$};
    \foreach \i in {2,3} \node[zero] at (2,-\i) {$0$};
    \node at (3,-1) {$\ast$};
    \node[piv, fill=teal!30] at (3,-2) {$\ast$};
    \node[zero] at (3,-3) {$0$};
    \node at (4,-1) {$\ast$};
    \node at (4,-2) {$\ast$};
    \node[piv, fill=orange!35] at (4,-3) {$\ast$};
    \node at (5,-1) {$\ast$};
    \node at (5,-2) {$\ast$};
    \node[piv, fill=orange!35] at (5,-3) {$\ast$};

    \draw[line width=0.6pt]
    (0.65,-0.65) -- (0.5,-0.65) -- (0.5,-3.5) -- (0.65,-3.5);
    \draw[line width=0.6pt]
    (5.35,-0.65) -- (5.5,-0.65) -- (5.5,-3.5) -- (5.35,-3.5);

    \node[anchor=west, text=blue!55!black]   at (5.8,-1) {$S_1 = \{g_1, g_2\}$};
    \node[anchor=west, text=teal!50!black]   at (5.8,-2) {$S_2 = \{g_3\}$};
    \node[anchor=west, text=orange!65!black] at (5.8,-3) {$S_3 = \{g_4, g_5\}$};
  \end{tikzpicture}%
}

\newcommand{\rankpanelsetup}{%
  \begin{tikzpicture}[baseline=(current bounding box.center), x=1.1cm, y=1.3cm]
    \draw[->, thick] (0,0) -- (5.0,0) node[below=1pt] {\small $x_2$};
    \draw[->, thick] (0,0) -- (0,3.3) node[above=1pt]  {\small $x_1$};

    \draw[semithick, blue!55!black]   (0.5, 1)   -- (2.5, 2.9);
    \draw[semithick, blue!55!black]   (0.5, 1)   -- (3.3, 1.5);
    \draw[semithick, teal!55!black]   (1.2, 0.4) -- (2.5, 1.0);
    \draw[semithick, orange!70!black] (3.0, 0.6) -- (4.2, 1.7);
    \draw[semithick, orange!70!black] (3.0, 0.6) -- (4.6, 0.8);

    \node[circle, fill=blue!25,   draw=blue!55!black,   line width=0.7pt,
    inner sep=1.7pt, label={below:\footnotesize $z_1$}]  (z1) at (0.5, 1)   {};
    \node[circle, fill=teal!30,   draw=teal!55!black,   line width=0.7pt,
    inner sep=1.7pt, label={below:\footnotesize $z_2$}] (z2) at (1.2, 0.4) {};
    \node[circle, fill=orange!35, draw=orange!70!black, line width=0.7pt,
    inner sep=1.7pt, label={below:\footnotesize $z_3$}] (z3) at (3.0, 0.6) {};

    \node[cross out, draw=blue!55!black,   thick, minimum size=5pt,
      inner sep=0pt,
    label={above:\footnotesize $g_1$}] at (2.5, 2.9) {};
    \node[cross out, draw=blue!55!black,   thick, minimum size=5pt,
      inner sep=0pt,
    label={above:\footnotesize $g_2$}] at (3.3, 1.5) {};
    \node[cross out, draw=teal!55!black,   thick, minimum size=5pt,
      inner sep=0pt,
    label={below:\footnotesize $g_3$}] at (2.5, 1.0) {};
    \node[cross out, draw=orange!70!black, thick, minimum size=5pt,
      inner sep=0pt,
    label={above:\footnotesize $g_4$}] at (4.2, 1.7) {};
    \node[cross out, draw=orange!70!black, thick, minimum size=5pt,
      inner sep=0pt,
    label={below:\footnotesize $g_5$}] at (4.6, 0.8) {};
  \end{tikzpicture}%
}
\newcommand{\rankpanel}[6]{%
  \begin{tikzpicture}[x=1.1cm, y=1.3cm]
    \fill[vregion] (0, 0) rectangle (#1, #2);

    \draw[->, thick] (0,0) -- (5.0,0) node[below=1pt] {\small $x_2$};
    \draw[->, thick] (0,0) -- (0,3.3) node[above=1pt]  {\small $x_1$};

    \draw[slice] (0, #2) -- (4.8, #2);

    \draw[threshold] (#1, 0) -- (#1, #2);
    \draw[threshold] (#3, 0) -- (#3, #4);

    \draw[vwarrow] (#1, #2) -- (#3, #4);
    \node[above left,  font=\footnotesize, inner sep=1pt] at (#1, #2) {$v$};
    \node[above right, font=\footnotesize, inner sep=1pt] at (#3, #4) {$w$};

    \node[gen, label={below:\footnotesize $z_1$}]  (z1) at (0.5, 1)   {};
    \node[gen, label={below:\footnotesize $z_2$}] (z2) at (1.2, 0.4) {};
    \node[gen, label={below:\footnotesize $z_3$}] (z3) at (3.0, 0.6) {};

    \node[syz, label={above:\footnotesize $g_1$}] (g1) at (2.5, 2.9) {};
    \node[syz, label={above:\footnotesize $g_2$}] (g2) at (3.3, 1.5) {};
    \node[syz, label={below:\footnotesize $g_3$}] (g3) at (2.5, 1.0) {};
    \node[syz, label={above:\footnotesize $g_4$}] (g4) at (4.2, 1.7) {};
    \node[syz, label={below:\footnotesize $g_5$}] (g5) at (4.6, 0.8) {};

    \draw[assign] (z1) -- (g1);
    \draw[assign] (z1) -- (g2);
    \draw[assign] (z2) -- (g3);
    \draw[assign] (z3) -- (g4);
    \draw[assign] (z3) -- (g5);

    \foreach \sg/\zg in {#6} {
      \draw[assignblock] (z\zg) -- (g\sg);
      \node[syzactive] at (g\sg) {};
      \node[genkilled] at (z\zg) {};
    }

    \foreach \i in {#5} { \node[gencontrib] at (z\i) {}; }
  \end{tikzpicture}%
}

Let's see how to compute the rank invariant from a
  \Grobner{} basis using \Cref{thm:rankinv}.
  Consider the following example generator-syzygy arrangement.
  Generators are represented by circles, syzygies by crosses, and \(g_j
\in S_i\) is represented by a line drawn from \(g_j\) to \(z_i\):

\begin{center}
  \pivotmatrix \hspace{1em} \rankpanelsetup
\end{center}

We now compute the rank invariant \(\rho(v, w)\) for
  various choices of \(v\) and \(w\). In each diagram, a solid black
  circle indicates a generator that is contributing to the rank
  invariant, and a red cross indicates a syzygy that has killed its
  assigned generator. In the following diagram, there are two active
  generators \(z_1, z_2\) with grades \(\leq v\) which do not have any
  syzygies lying below \(w\). The generator \(z_3\) is not active,
since \(\grade(z_3) \not\leq v\). So, the rank invariant \(\rho(v,w)\) is 2:
\begin{center}
  {\rankpanel{1.5}{2}{2.3}{2}{1,2}{}}
\end{center}
Let's see what happens if we shift \(w\) to the right.
  Now we have \(g_3 \leq w\), meaning that \(z_2\) is killed. Although
  \(g_1\) lies to the left of \(w\), it does not lie below it, so
\(g_1\) does not kill \(z_1\). We can therefore compute \(\rho(v,w) = 1\).
\begin{center}
  {\rankpanel{1.5}{2}{2.8}{2}{1}{3/2}}
\end{center}
If we shift \(w\) even further to the right, we find
that \(g_2 \leq w\), killing \(z_1\). The rank invariant is now \(0\).
\begin{center}
  {\rankpanel{1.5}{2}{3.5}{2}{}{2/1,3/2}}
\end{center}

\subsubsection{Computing persistence landscapes}

We will now use the results in the previous section in order to
compute persistence
landscapes. We refer to the collection \(\{(z_i, S_i)\}_{1 \leq i \leq n}\) as a
\textit{sparse representation} of the persistence landscape of
$H$. Using \Cref{thm:rankinv} we can formulate an algorithm (\Cref{alg:landscapes}) to evaluate the landscape from a sparse
representation.

\begin{algorithm}[tbp]
  \caption{\textsc{EvaluateLandscape}}
  \label{alg:landscapes}
  \begin{algorithmic}[1]
    \Require{A sparse representation $\{(z_i, S_i)\}$ of a
      persistence module $H$, a grade $v\in \Z^r$, and a positive
    integer $k\in \N$.}

    \Ensure{The evaluation $\lambda^{e_r}(k, v)$ of the $k$th
      multiparameter persistence landscape of $H$ at $v$ in the \(e_r\)
    direction.}

    \State{\(D \gets \emptyset\)}
    \For{$z_i\in Z$ such that $\grade(z_i)\leq v$}
    \State{$\ell \gets v_r-\grade(z_i)_r$}
    \State{\(h \gets \infty\)} \Comment{How big can \(h\) be and have
    \(\grade(g) \not\leq v + he_r\) for every \(g \in S_i\)?}
    \For{$g\in S_i$ in colexicographical order}
    \If{$\grade(g)_j \leq v_j$ for all \(1 \leq j < r\)}
    \State{$h \gets \grade(g)_r - v_r - 1$} \Comment{\(\grade(g) \leq
    v + (h+1)e_r\)}
    \Break \Comment{Any later \(g\) will have a bigger \(\grade(g)_r\)}
    \EndIf
    \EndFor
    \State{append $\max(\min(\ell, h), 0)$ to $D$ }
    \EndFor

    \State \Return \(\kmax(D)\)
  \end{algorithmic}
\end{algorithm}

\begin{theorem}
  \Cref{alg:landscapes} is correct.
\end{theorem}
\begin{proof}
  Recall that we wish to return the largest value of \(t\) such that
  \(\rho(v - te_r, v+te_r) \geq k.\) By \Cref{thm:rankinv},
  this is the largest \(t\) such that there are at least \(k\)
  generators \(z_i \in Z\) satisfying \(\grade(z_i) \leq v - te_r\)
  and for which there are no corresponding syzygies \(g \in S_i\)
  satisfying \(\grade(g) \leq v + te_r\). If no such \(t\) exists
  then we return \(0\).

  For each \(z_i \in Z,\) set \(t_i \geq 0\) to be the largest value
  of \(t\) such that \(\grade(z_i) \leq v - t{e_r}\) and such that
  there is no \(g \in S_i\) with \(\grade(g) \leq v + t{e_r}\). If no
  such \(t\) exists then we set \(t_i = 0\). Write \(D\) for the set
  of all such \(t_i\). Then it can be seen that \(\lambda_k^{e_r}(v)
  = \kmax (D)\).

  We now claim that the outer loop of \Cref{alg:landscapes}
  computes the set \(D.\) In particular we claim that for each
  \(z_i\) considered, the corresponding value \(t_i\) is appended to
  the list \(D\). To see this, first observe that if \(g \in S_i\)
  has \(\grade(g)_j > v_j\) for any \(1 \leq j < r\) then clearly
  \(\grade(g) > v + te_r\) for all \(t \geq 0.\) However if
  \(\grade(g)_j \leq v_j\) for all \(1 \leq j < r\) then, setting
  \(h_g = \grade(g)_r - v_r\) we find that \(\grade(g) \leq v +
  h_ge_r\), so that \(t_i \leq h_g - 1\). Moreover, if \(\grade(g')
  \geq_\mathrm{colex} \grade(g)\) then \(h_{g'} \geq h_{g}\). It
  therefore follows that if \(g_0\) is colex-minimal over all \(g \in
  S_i\) with \(\grade(g)_j \leq v_j\) for all \(1 \leq j < r\) then
  \(\grade(g) \not\leq v + (h_{g_0} - 1)e_r\) for all \(g \in S_i\).
  We conclude that \(t_i\) is indeed the value appended to \(D.\)
\end{proof}

\begin{proposition}
  The runtime of \Cref{alg:landscapes} is \(O(m + n)\) where
  \(m\) is the size of the given \Grobner{} basis \(G\) and \(n\) is the number of generators in a minimal presentation \(P_1 \to P_0 \to
  H\) for \(H.\)
\end{proposition}
\begin{proof}
The outer loop has \(n\) iterations, and in each iteration \(i\) the inner loop checks at most \(\left| S_i \right|\) elements.
\end{proof}

We have implemented \Cref{alg:landscapes} in muphasa-ls, a fork of
Muphasa~\cite{muphasa}, available at
\url{https://github.com/katherine-benjamin/muphasa-ls/}. In particular,
the implementation allows for the computation of persistence
landscapes for the spatiotemporal-Rips trifiltration defined on
a spatiotemporal trajectory in \Cref{def:interlevel-rips}.

\subsection{Persistence on forest clouds}
\label{s:forest_cloud}

This section discusses persistent homology computation on time series point clouds with lineage and appearance/disappearance.

\subsubsection{Ancestry and trees}

Through time, a point in a cloud traces out a path or a track.  When a path splits, from the forward-moving perspective of time a point may cease to exist and there are one or more paths marked as children.  From the backward-moving perspective, a path terminates and has a parent.  We call point clouds where all points have a single common ancestor a \emph{tree cloud}, and when there are multiple trees we name it a \emph{forest cloud}.  

For persistent homology on time series point clouds --- to construct a filtration of simplicial complexes --- each point must have a position at all times.  To resolve this challenge for tree and forest clouds, we use the position of the parent as the position of the child at times before the child split from its parent.  

\begin{definition}
    A \emph{forest cloud} consists of a set of points \(X_t\) for each time \(1 \leq t \leq T\) along with a series of spatial embeddings \(\gamma_t  \colon X_t \to \R^D\). In addition, we have a sequence of \emph{descendant} maps \(\xi_t \colon X_t \to \mathcal{P}(X_{t+1})\) for each \(1 \leq t < T\) such that every \(y \in X_{t+1}\) lies in \(\xi_t(x)\) for at most one \(x \in X_t\). If \(y \in \xi_t(x)\) we say that \(x\) is the \emph{parent} of \(y\) and \(y\) is a \emph{child} of \(x\).
\end{definition}

To compute a spatiotemporal-Rips filtration of a forest cloud, we transform a forest cloud into a time-varying (pseudo)metric space. Let \(\mathcal{L}\) be its set of leaves, i.e.\ the set of all points across time which have no children.  Fix a time \(t\) and two leaves \(L_1, L_2 \in \mathcal{L}\).  If both \(L_1, L_2\) are present at time \(t\), either themselves or via an ancestor (i.e.\ a transitive parent), then \(d_t(L_1, L_2)\) is defined to be the distance between those two points under the embedding \(\gamma_t\).
Otherwise at least one of the leaves is absent at \(t\), and \(d_t(L_1, L_2) = \infty\). From this sequence of (pseudo)metrics, the spatiotemporal Rips filtration for a forest cloud is computed just as with a plain point cloud, except that a leaf \(L\) is a vertex in the window \([t_1, t_2]\) only if it is present at some time in that window.

\subsubsection{Iterative backsampling of time series forest clouds}
\label{s:iterative_backsampling}

\begin{figure}[h]
\centering
\includegraphics{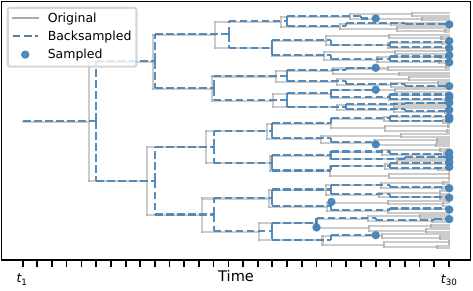}
\caption{\textbf{Iterative backsampling of a tree cloud.} \\ 
Sampling with a target of at least $20$ points at each of $30$ sampled time points, starting from the final time $t_{30}$.  At $t_{25}$, five additional points were added to bring the sample back up to $20$ points.  This repeats until the start time, producing backsampled trees and spatiotemporal forest clouds.
}
\label{fig:iterative_backsampling}
\end{figure}

In a forest cloud, particularly one coming from cell tracking in embryo, tissue, or organism development, there may be many more points at the end of an experiment.  Due to cell death or other reasons, trees may not exist for the entire duration of an experiment.  Further, for the purposes of reasonable performance in compute time and density of the spatio-temporal sample, we would like approximately $N$ spatial points at each time sample used to compute a sparse landscape.  
Hence, we developed a sampling method for forest clouds we call ``iterative backsampling'', illustrated in Figure~\ref{fig:iterative_backsampling}.

Suppose we have $M$ time samples ${t_i}$.  For each time sample in last-to-first order, do the following.  Let $t_i$ be the current time sample.  Let $Q$ be the number of points we already have sampled at $t_i$ (at the start of the process before any sampling, $Q=0$).  Draw $N-Q$ samples at random from all the points in the cloud at $t_i$, excluding those already in the sample.  For each drawn point, include its ancestors at all \emph{earlier} sample times.  Advance to $t_{i-1}$ and repeat, until point samples have been drawn for every time point.

This does not guarantee $N$ points at every time point, because there may simply be not enough points available.  The method merely samples uniformly at random among available points at each time (those not already included by virtue of ancestry). It also does not provide guarantees on spatial equidistribution, but could be modified to bias towards this if desired.  The main advantage is that it provides a method to cut down from very large forst cloud data sets for study using persistent homology.

We also note that this method for iteratively backsampling a forest cloud may produce more trees than were sampled from.  If a tree starts and divides between sampled times, that ancestor is missing when tracing ancestors.  Hence, two sample points from the same lineage tree may lie in different trees after sampling.

We developed a Python software package called Treecloud \cite{treecloud_zenodo} to provide a generic interface to sample generate and sample from tree cloud and forest cloud data sets, including file formats commonly used for cell tracks, for example \cite{hirsch2022tracking,mskcc_confocal}.  

\clearpage

\setcounter{table}{0}
\renewcommand{\thetable}{S\arabic{table}}

\renewcommand{\theHtable}{S\arabic{table}}
\section*{Supplementary Tables}

\bigskip

\begin{table}[!h]
\centering
\begin{tblr}{
  width = \linewidth,
  colspec = {Q[l] *{7}{X[c, si={table-format=-1.3, detect-weight=true}]}},
  row{1} = {font=\bfseries},
  cell{4}{6} = {font=\bfseries},
  cell{5}{8} = {font=\bfseries},
  cell{6}{8} = {font=\bfseries},
  cell{7}{8} = {font=\bfseries},
  hline{2} = {2-8}{0.05em},
  hline{3} = {3-8}{0.05em},
}
\toprule
\SetCell[r=3]{l} {Target} & \SetCell[c=7]{c} {Cross-validated mean $R^2$} & & & & & & \\
 & \SetCell[r=2]{c} {Mean swarm size} & \SetCell[c=2]{c} {$H_0$} &  & \SetCell[c=2]{c} {$H_1$} &  & \SetCell[c=2]{c} {$H_0{+}H_1$} &  \\
 &  & {1PH} & {3PH} & {1PH} & {3PH} & {1PH} & {3PH} \\
\midrule
$C$ & 0.582 & 0.674 & 0.676 & 0.687 & 0.776 & 0.716 & 0.753 \\
$\ell$ & 0.436 & 0.605 & 0.601 & 0.616 & 0.623 & 0.618 & 0.628 \\
$P$ & 0.456 & 0.701 & 0.797 & 0.732 & 0.822 & 0.740 & 0.842 \\
$M$ & -0.206 & 0.412 & 0.468 & 0.275 & 0.390 & 0.419 & 0.479 \\
\bottomrule
\end{tblr}
\caption{Swarm dynamics: mean \(R^2\) of the random forest regressor for each target and feature set. 1PH: diagonal landscape points only. 3PH: full spatiotemporal landscape. Bold: best feature set per target.}
\label{si:swarm_r2}
\end{table}

\begin{table}[!h]
\centering
\begin{tblr}{
  width = \linewidth,
  colspec = {Q[l] *{3}{X[c, si={table-format=+1.3(2), separate-uncertainty=true, print-implicit-plus=true, detect-weight=true}]}},
  row{1,2} = {font=\bfseries},
  hline{2} = {2-4}{0.05em},
  cell{3}{3} = {font=\bfseries},
  cell{3}{4} = {font=\bfseries},
  cell{5}{2} = {font=\bfseries},
  cell{5}{3} = {font=\bfseries},
  cell{5}{4} = {font=\bfseries},
  cell{6}{2} = {font=\bfseries},
  cell{6}{3} = {font=\bfseries},
  cell{6}{4} = {font=\bfseries},
}
\toprule
\SetCell[r=2]{l} {Target} & \SetCell[c=3]{c} {Spatiotemporal gain $\Delta R^2$ (3PH $-$ 1PH)} & & \\
& {$H_0$} & {$H_1$} & {$H_0{+}H_1$} \\
\midrule
$C$ & 0.002(14) & 0.089(9) & 0.037(10) \\
$\ell$ & -0.004(13) & 0.007(14) & 0.010(19) \\
$P$ & 0.096(11) & 0.090(14) & 0.102(16) \\
$M$ & 0.056(41) & 0.115(37) & 0.060(40) \\
\bottomrule
\end{tblr}
\caption{Swarm dynamics: mean spatiotemporal gain \(\Delta R^2\)  from 1PH to 3PH for each target and homology degree over 15 cross-validation folds, with \qty{95}{\percent} paired \(t\)-confidence interval. Bold: interval excludes \num{0}.}
\label{si:swarm_gain}
\end{table}

\printbibliography[title={Supplementary references}]
\end{refsection}

\end{document}